\documentclass[11pt]{article}
\usepackage[utf8]{inputenc}
\usepackage{cite}

\title{{\Large \vspace{-0cm}   Anti-symplectic involutions, traceless $SU(2)$ character varieties of punctured surfaces, and instanton homology of webs  }}
\author{Mohamed Ghoneim and Christopher Scaduto} 

\date{}

\usepackage[a4paper, total={6in, 8.5in}]{geometry}
\usepackage{graphicx}

\usepackage{times}
\usepackage{pinlabel}
\usepackage{amssymb}
\usepackage{tikz-cd}
\usepackage{titling}
\usepackage{mathrsfs} 
\usepackage{booktabs}
\usepackage[all]{xy}
\usepackage{amsthm}
\usepackage{diagbox}
\usepackage{tabularx}
\usepackage{amscd}
\usepackage{enumitem}
\usepackage{caption}
\usepackage{nicefrac}
\usepackage{amsmath}
\usepackage{mathtools}
\usepackage{tikz}
\usepackage{mathabx}
\usepackage{dsfont}
\usepackage{lipsum}
\usepackage{mwe}
\usepackage{slashed}
\usepackage{rotating}
\usepackage{subcaption}
\usepackage[colorlinks,pagebackref,hypertexnames=false]{hyperref} \usepackage[alphabetic,backrefs,msc-links]{amsrefs}
\usepackage{epstopdf,pinlabel}
\definecolor{mint}{HTML}{239B56}
\hypersetup{
    colorlinks=true,
    linkcolor=blue,
    filecolor=magenta,      
    urlcolor=cyan,
    citecolor=mint
}
\usepackage{pgfplots}
\pgfplotsset{compat=newest}
\usetikzlibrary{shapes.geometric}

\definecolor{greenish}{HTML}{25BF00}

\definecolor{yellowish}{HTML}{BA7C00}

\newcolumntype{Y}{>{\centering\arraybackslash}X}

\usepackage{sectsty}

\sectionfont{\fontsize{12}{15}\selectfont}

\newcommand{\R}{\mathbb{R}}
\newcommand{\C}{\mathbb{C}}
\newcommand{\Z}{\mathbb{Z}}
\newcommand{\F}{\mathbb{F}}

\newtheorem{theorem}{Theorem}[section]
\newtheorem{prop}[theorem]{Proposition}

\newtheorem{corollary}[theorem]{Corollary}

\newcommand{\Addresses}{{
 \bigskip
 \footnotesize
Mohamed Ghoneim, \textsc{Dept. of Math., University of Miami, Coral Gables, FL 33124}\par\nopagebreak
 \textit{E-mail address}: \texttt{mxg2275@miami.edu}
}

{
 \bigskip
 \footnotesize
Christopher Scaduto, \textsc{Dept. of Math., University of Miami, Coral Gables, FL 33124}\par\nopagebreak
 \textit{E-mail address}: \texttt{cscaduto@miami.edu}
}}

\begin{document}

\maketitle

\begin{abstract}
{
The moduli space of flat $SU(2)$ connections on a surface with an odd number of punctures, with traceless holonomy conditions around the punctures, is a smooth monotone symplectic manifold. Given an orientation-reversing involution of the punctured surface, there is an induced anti-symplectic involution of the moduli space, and its fixed point set is a Lagrangian. We study such Lagrangians using Kronheimer and Mrowka's instanton homology of webs and recent work of the second author with Daemi. Several applications are given, including results on non-orientable real Lagrangian surfaces in the five-point blowup of the complex projective plane with its anti-canonical symplectic structure.
}
\end{abstract}

\vspace{1.5cm}

\section{Introduction}

A central problem in symplectic topology is to determine whether two given Lagrangians $L$ and $L'$ in a symplectic manifold $X$ can be displaced by a Hamiltonian isotopy. That is, does there exist a Hamiltonian isotopy $\phi_t$ of $X$ such that $\phi_0$ is the identity and $L\cap \phi_1(L')$ is empty? Lagrangian Floer homology of $L$ and $L'$, when defined, provides an obstruction to displaceability \cite{floer-lagrangian}. Indeed, if $L$ and $L'$ can be displaced by Hamiltonian isotopy, then the Lagrangian Floer homology of $L,L'$ must vanish. However, computing Lagrangian Floer homology is often difficult. 

Consider the special case where $X$ can be identified with a moduli space $M_{g,n}$ of flat $SU(2)$ connections on a genus $g$ Riemann surface with $n$ punctures, with traceless holonomy conditions around the punctures. For $n$ odd, this is a smooth manifold with a preferred symplectic structure. There is an expectation, guided by a version of the Atiyah--Floer conjecture, that the displacement problem can be studied using the instanton Floer homology of links in $3$-manifolds developed by Kronheimer and Mrowka \cite{yaft, km-unknot}. Indeed, an Atiyah--Floer correspondence was established by Daemi, Fukaya and Lipyanskiy \cite{dfl} in a related setting, where the relevant moduli space $M_g^{\text{odd}}$ has $-1$ holonomy around the punctures. More recently, the second author and Daemi \cite{ds-punctured} successfully implemented a strategy to study Lagrangians in $M_{g,n}$ using instanton homology, one which does not require the proof of an Atiyah--Floer conjecture.

\subsubsection*{Anti-symplectic involutions and character varieties of webs}

In the current article, we bring the methods of \cite{ds-punctured} to bear on Lagrangians in $M_{g,n}$ that arise from anti-symplectic involutions. Write $\Sigma_{g,n}$ for the data of a closed orientable surface $\Sigma$ of genus $g$ and a set of $n$ marked points $\mathcal{P}\subset \Sigma$, where $n$ is odd. Any orientation-reversing involution 
\[
    \tau:\Sigma_{g,n}\to \Sigma_{g,n}
\]
induces, by pullback, an anti-symplectic involution on the moduli space, which we write as
\[
    \tau^\ast: M_{g,n}\to M_{g,n}.
\]
In the setting where the holonomy condition around the marked points is $-\text{id}$ instead of traceless, the induced involutions $\tau^\ast$ and their fixed point sets have been studied extensively, often from the algebro-geometric viewpoint; see for example \cite{baird-modfixed,schaffhauser,biswas-etal,liu-schaffhauser}. 

There is also a symplectic involution on $M_{g,n}$ denoted $\phi_{\text{Fix}(\tau)}$ defined by
\[
    \phi_{\text{Fix}(\tau)}([A]) = [A\otimes \xi]
\]
where $[A]$ is a gauge equivalence class of a flat $SU(2)$ connection $A$ on the punctured surface, and $\xi$ is a flat real line bundle determined by the mod $2$ Poincar\'{e} dual of the fixed point set of $\tau$. The maps $\tau^\ast$ and $\phi_{\text{Fix}(\tau)}$ commute, and the composition is anti-symplectic. Thus
\[
     \Lambda_\tau := \textup{Fix}(\tau^\ast \circ \phi_{\text{Fix}(\tau)}) \subset M_{g,n}
\]
is an embedded Lagrangian. In contrast to the Lagrangians that come from compression bodies studied in \cite{ds-punctured}, these fixed point set Lagrangians are sometimes non-orientable. 

\begin{theorem}\label{thm:nondisptwoinvs}
    Let $\tau$ and $\tau'$ be orientation-reversing involutions of $\Sigma_{g,n}$ where $n$ is odd and either $g>0$ or $n>1$. Then $\Lambda_{\tau}$ and $\Lambda_{\tau'}$ cannot be displaced by Hamiltonian isotopy in $M_{g,n}$.
\end{theorem}

\noindent The case $g=0$ and $n=1$ is the only case where the moduli space $M_{g,n}$ is empty. In particular, in all other cases, by the above theorem, the Lagrangian $\Lambda_\tau$ is nonempty. 

The resolution of the Arnold--Givental Conjecture by Bai--Shelukhin--Wang--Xu \cite{agconj} shows that for a closed symplectic manifold $X$ with anti-symplectic involution $\tau_X$, and a Hamiltonian diffeomorphism $\phi$ of $X$ for which $L$ and $\phi(L)$ are transverse where $L=\text{Fix}(\tau_X)$, we have
\[
    \# \left(\phi(L) \cap L\right) \geq \dim_{\Z/2} H_\ast( L; \Z/2).
\]
In particular, we note that this inequality implies the case of Theorem \ref{thm:nondisptwoinvs} when the two involutions are equal, so long as one knows that the Lagrangian $\Lambda_\tau$ is nonempty.

Our proof of Theorem \ref{thm:nondisptwoinvs} follows the techniques of \cite{ds-punctured}, which require the realization of $\Lambda_\tau$ as the character variety of a web in a $3$-manifold. For our purposes, a {\emph{web}} is a pair $(Y,K)$ where $Y$ is a compact oriented connected $3$-manifold and $K$ is an embedded graph in $Y$ whose univalent vertices meet $\partial Y$ transversely and $K$ is otherwise disjoint from $\partial Y$, and $K$ has only trivalent vertices in the interior of $Y$. We say that $(Y,K)$ has boundary $\Sigma_{g,n}$ if the boundary of $Y$ is identified with $\Sigma$ and the univalent vertices of $K$ are the $n$ marked points on $\Sigma$. Consider the moduli space
\[
    \mathfrak{X}(Y,K)
\]
of flat $SU(2)$ connections on $Y\smallsetminus K $ with traceless holonomy around meridians of the edges of $K$. There is map induced by restriction of flat connections to the boundary:
\[
    \mathfrak{r}:\mathfrak{X}(Y,K)\to M_{g,n}
\]

\begin{figure}[t]
      \centering
  \includegraphics[scale=0.4]{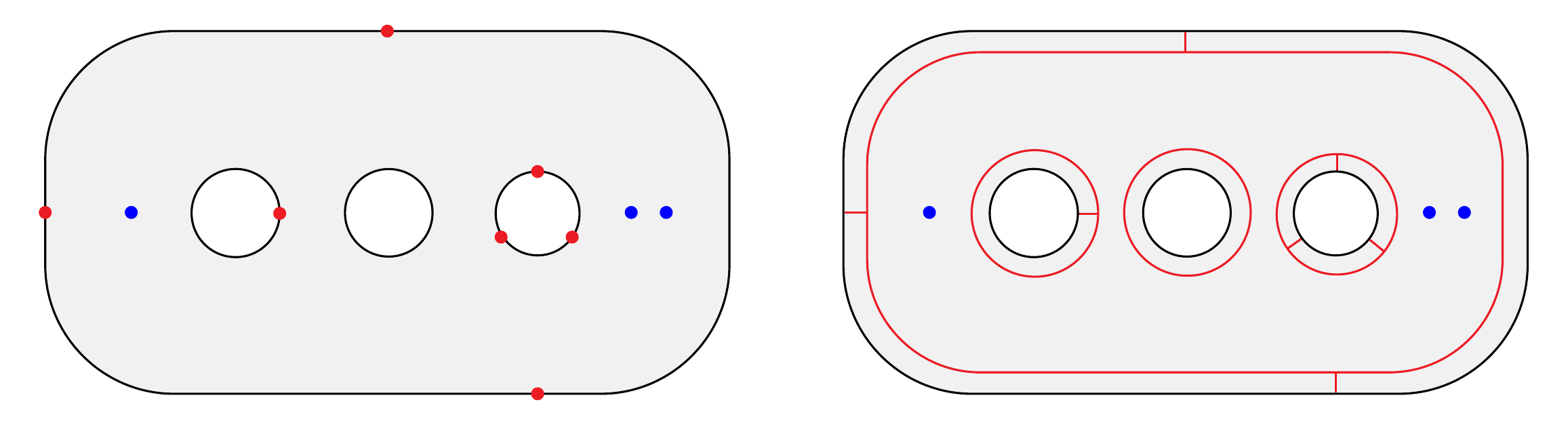}
  \caption{\small Left: the quotient of an orientation-reversing involution $\tau:\Sigma_{3,13}\to \Sigma_{3,13}$. In this example, $\tau$ fixes $7$ of the marked points, and acts freely on the other $6$. Right: to construct the web $(Y_\tau,K_\tau)$, first form a graph in $\Sigma/\tau$ obtained by pushing in a copy of the boundary, and for each marked point on the boundary add a prong that connects the marked point to the pushoff of the boundary. Then proceed to Figure \ref{fig:introweb2}.}
  \label{fig:introweb1}
\end{figure}

Let $\tau:\Sigma_{g,n}\to \Sigma_{g,n}$ be an orientation-reversing involution. There is an induced orientation-preserving involution $\widetilde \tau$ of $[-1,1]\times \Sigma_{g,n}$ given by $\widetilde \tau(t,y)=(-t,\tau(y))$. Consider the web $(Y_\tau,K_\tau)$ defined as follows, where $\mathcal{P}\subset \Sigma$ is the set of $n$ points:
\begin{align*}
    Y_\tau & = \left( [-1,1]\times \Sigma \right)/\widetilde\tau \\[2mm]  K_\tau & = \left( [-1,1]\times \mathcal{P}\cup \{0\}\times \text{Fix}(\tau) \right) /\widetilde \tau
\end{align*}
The boundary of $(Y_\tau,K_\tau)$ may be identified with $\Sigma_{g,n}$.

\begin{theorem}\label{thm:webintro}
    The map $\mathfrak{r}:\mathfrak{X}(Y_\tau,K_\tau)\to M_{g,n}$ is a double covering onto $\Lambda_\tau \subset M_{g,n}$.
\end{theorem}

\noindent The proof of this result follows a familiar strategy which involves pulling back the relevant connections on $(Y_\tau,K_\tau)$ to its (branched) double covering $[-1,1]\times \Sigma$, and identifying such pullbacks with connections that are invariant under the relevant involution. Although the setup differs in several places, it follows a similar pattern as in \cite{saveliev-poudel}, for example.

\begin{figure}[t]
      \centering
  \includegraphics[scale=0.45]{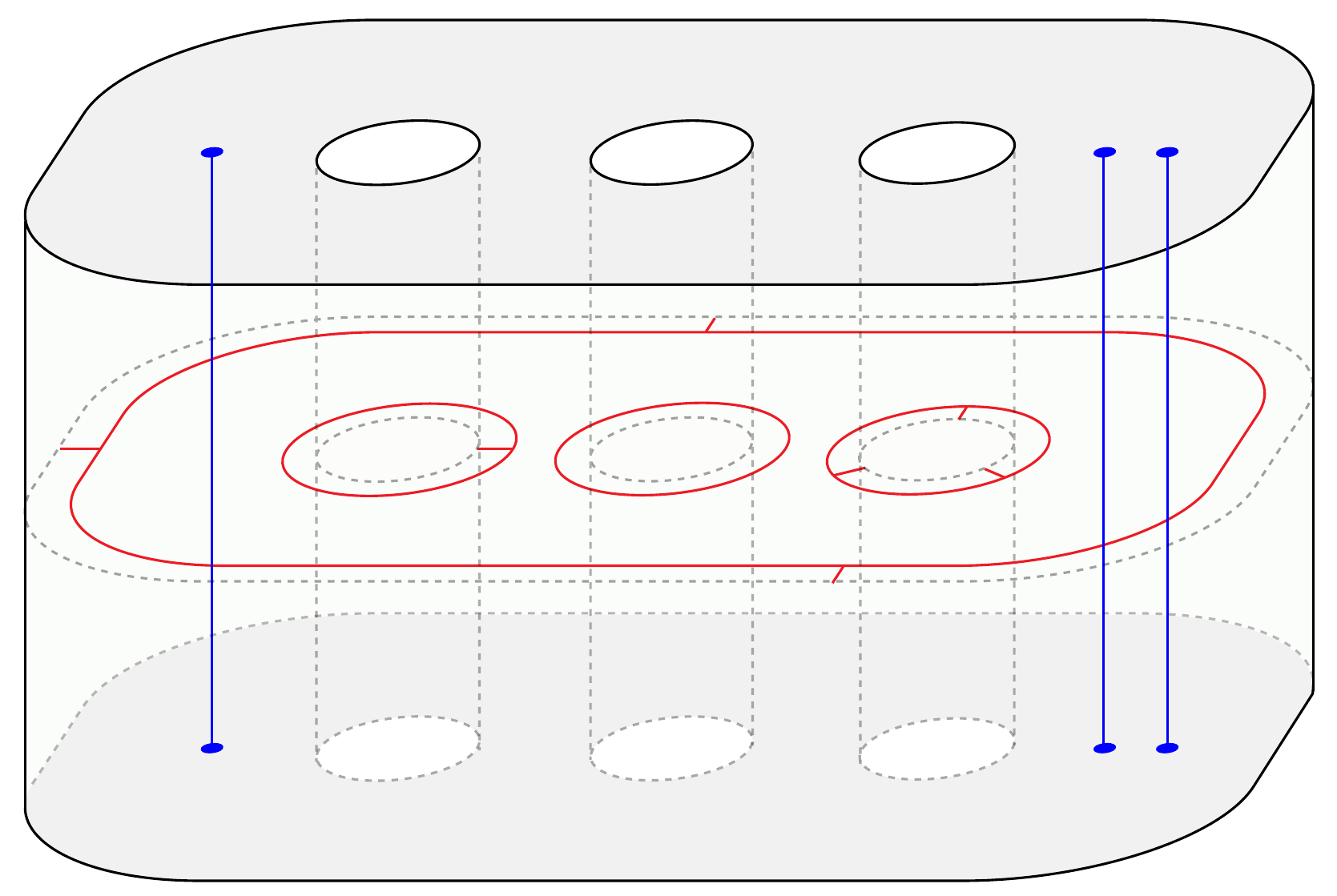}
  \caption{\small The web $(Y_\tau,K_\tau)$ associated to the involution $\tau:\Sigma_{3,13}\to \Sigma_{3,13}$ of Figure \ref{fig:introweb1}. The $3$-manifold $Y_\tau$ is the thickened quotient surface $[-1,1]\times \Sigma/\tau$ and the web $K_\tau$ is the union of the graph in $\{0\}\times \Sigma/\tau$ described in Figure \ref{fig:introweb1} and the intervals $[-1,1]\times \{p\}$ where $p$ runs over marked points in the interior of $\Sigma/\tau$. In this example $Y_\tau$ is a solid genus $3$ handlebody.}
  \label{fig:introweb2}
\end{figure}

An alternative description of the web $(Y_\tau,K_\tau)$ is as follows. First, recall that there is a dichotomy of orientation-reversing surface involutions $\tau:\Sigma\to \Sigma$, in that either
\begin{itemize}
    \item $\Sigma/\tau$ is orientable, or equivalently, $\Sigma\smallsetminus \textup{Fix}(\tau)$ is disconnected; or
    \item $\Sigma/\tau$ is non-orientable, or equivalently, $\Sigma\smallsetminus \textup{Fix}(\tau)$ is connected.
\end{itemize}
Suppose we are in the first case. Then take the oriented surface with boundary $\Sigma/\tau$ and thicken it to obtain the $3$-manifold $Y_\tau=[-1,1]\times (\Sigma/\tau)$ with boundary homeomorphic to $\Sigma$. The web $K_\tau$ is then the union of three types of edges in the thickened surface $Y_\tau$:
\begin{itemize}
    \item intervals $[-1,1]\times \{p\}\subset Y_\tau$ where $p\in(\mathcal{P}\smallsetminus \textup{Fix}(\tau))/\tau$; 
    \item components of $\textup{Fix}(\tau)\subset \Sigma$ that are pushed slightly into the interior of $Y_\tau$;
    \item for each $p \in\mathcal{P}\cap \textup{Fix}(\tau)$, a prong from $\partial Y_\tau = \Sigma$ to the pushed-in component of $\textup{Fix}(\tau)$.
\end{itemize}
The construction is most easily understood through pictures: see Figures \ref{fig:introweb1} and \ref{fig:introweb2}.
The description in the case where $\Sigma/\tau$ is non-orientable is similar as above, except that in that case $Y_\tau$ is a non-trivial interval-bundle over $\Sigma/\tau$ determined by $\tau$.

\subsubsection*{Non-orientable Lagrangians in the $5$-point blowup of $\mathbb{C}\mathbb{P}^2$}

A particular case of interest is that of $M_{0,5}$. There is an identification of symplectic manifolds
\[
    M_{0,5} = \text{Bl}_5\mathbb{C} \mathbb{P}^2
\]
where $\text{Bl}_5\mathbb{C} \mathbb{P}^2 =\smash{\mathbb{C}\mathbb{P}^2 \# 5 \overline{\mathbb{C}\mathbb{P}}^2}$ is the symplectic del Pezzo surface obtained as a $5$-point blowup of the projective plane with an anticanonical K\"{a}hler form.  A main result of \cite{ds-punctured} is the classification of Hamiltonian isotopy classes of Lagrangian spheres in this del Pezzo surface. Namely, upon choosing an identification $M_{0,5}= \text{Bl}_5\mathbb{C} \mathbb{P}^2$ there is a bijection from signed curves in $\Sigma_{0,5}$:
\begin{equation*} 
    \left\{ \begin{array}{cc} \textup{essential, non-peripheral, simple closed }  \\ \textup{ curves in }\Sigma\smallsetminus\mathcal{P} \textup{ up to isotopy}  \end{array}\right\} \times \{-, + \} \longrightarrow  \left\{ \begin{array}{cc} \textup{Lagrangian spheres in } \text{Bl}_5\mathbb{C} \mathbb{P}^2 \\ \textup{ up to Hamiltonian isotopy}\end{array}\right\}
\end{equation*}
Here $\Sigma_{0,5}=(\Sigma,\mathcal{P})$ is the sphere with five points $\mathcal{P}=\{p_1,\ldots,p_5\}$. It is also shown in \cite{ds-punctured} that two distinct Hamiltonian isotopy classes of Lagrangian spheres can be displaced if and only if the corresponding curves in $\Sigma_{0,5}$ (forgetting signs) can be displaced by isotopy in $\Sigma_{0,5}$. We use the notation $\Lambda_\gamma^\epsilon$ for the Lagrangian sphere associated to the signed curve $(\gamma,\epsilon)$, where $\epsilon\in \{-,+\}$.

These results provide evidence of how the intersection theory of Lagrangian spheres in $\text{Bl}_5\mathbb{C} \mathbb{P}^2$ is governed by ordinary intersection theory of curves in $\Sigma_{0,5}$. Further evidence of this theme is provided by the following, which addresses the relation between Lagrangian spheres in $\text{Bl}_5\mathbb{C} \mathbb{P}^2$ and the Lagrangians $\Lambda_\tau$ associated to orientation-reversing involutions of $\Sigma_{0,5}$.

\begin{theorem}\label{thm:introcp2blowupfirstresult}
    Let $\tau$ be an orientation-reversing involution of $\Sigma_{0,5}$. Let $\gamma$ be an essential, non-peripheral, simple closed curve in $\Sigma\smallsetminus \mathcal{P}$ and $\epsilon\in \{+,-\}$. Then the following are equivalent:
    \begin{enumerate}[label=\textup{(\roman*)}]
        \item \label{list:item1tfae5ptblowupintro} $\Lambda_\tau$ and $\Lambda_\gamma^\epsilon$ are displaceable by Hamiltonian isotopy in $\textup{Bl}_5\mathbb{C} \mathbb{P}^2$.
        \item \label{list:item2tfae5ptblowupintro} $\gamma$ and $\tau(\gamma)$ are not isotopic and are displaceable by isotopy in $\Sigma_{0,5}$.
        \item \label{list:item3tfae5ptblowupintro} $\gamma$ and $\textup{Fix}(\tau)$ are displaceable by isotopy in $\Sigma_{0,5}$.
    \end{enumerate}    
\end{theorem}

Up to topological equivalence, there are three orientation-reversing involutions of $\Sigma_{0,5}$. Indeed, the involution $\tau:\Sigma\to \Sigma$ is equivalent to reflection of the sphere across an equator, and the three possibilities for how $\tau$ permutes the set of five marked points $\mathcal{P}\subset \Sigma$ are given by
\[
  | \mathcal{P}\cap \text{Fix}(\tau) | \in \{1,3,5\}.
\]
Fixing $\tau$, it is simple to inspect for which $\gamma$ condition \ref{list:item3tfae5ptblowupintro} holds, leading to the following.

\begin{corollary}\label{cor:inv05case}
    Let $\tau$ be an orientation-reversing involution of $\Sigma_{0,5}$. If  $| \mathcal{P}\cap \textup{Fix}(\tau) |=1$ then there are exactly four Hamiltonian isotopy classes of Lagrangian spheres in $\textup{Bl}_5\mathbb{C} \mathbb{P}^2$ that can be displaced from $\Lambda_\tau$. Otherwise, $\Lambda_\tau$ intersects every Lagrangian sphere in $\textup{Bl}_5\mathbb{C} \mathbb{P}^2$.
\end{corollary}

Further insight is gained here by identifying the Lagrangians $\Lambda_\tau$ with an algebro-geometric construction of non-orientable Lagrangians in $\textup{Bl}_5\mathbb{C} \mathbb{P}^2$ as we now explain.

Let $n=r+2s$ where $r,s\in \Z_{\geq 0}$. Choose $n$ points in $\smash{\mathbb{C}\mathbb{P}^2}$ which are generic, in the sense that no three points are colinear. Assume $r$ of the points are real, while the remaining points are grouped into $s$ complex conjugate pairs. Then complex conjugation extends to the blowup $\text{Bl}_n \mathbb{C}\mathbb{P}^2$ at these points, and its real locus, the fixed point set, is the real blowup of the real projective plane at $r$ points, diffeomorphic to $(r+1)\mathbb{R}\mathbb{P}^2$. In the cases $1\leq n \leq 5$, $\text{Bl}_n \mathbb{C}\mathbb{P}^2$ is del Pezzo, and it has a symplectic structure induced by an anti-canonical K\"{a}hler form for which complex conjugation is an anti-symplectic map, and the real locus is thus a Lagrangian submanifold. Let us call any such
\[
    (r+1)\mathbb{R}\mathbb{P}^2 \subset \text{Bl}_n \mathbb{C}\mathbb{P}^2
\]
constructed in this way, up to symplectomorphism, a {\emph{real Lagrangian}} in the symplectic del Pezzo surface. We will show that the Lagrangian $\Lambda_\tau$ associated to an orientation-reversing involution $\tau$ of $\Sigma_{0,5}$ is a real Lagrangian in this sense. In particular, we have a map
\begin{equation*} 
    \left\{ \begin{array}{cc} \textup{ orientation-reversing involutions } \\  \tau  \textup{ of } \Sigma_{0,5} \textup{ with } |\textup{Fix}(\tau)\cap \mathcal{P}|=r \end{array}\right\}  \longrightarrow  \left\{ \begin{array}{cc} \textup{real Lagrangian $(r+1)\mathbb{R}\mathbb{P}^2$'s in } \\  \text{Bl}_5\mathbb{C} \mathbb{P}^2 \textup{ up to Hamiltonian isotopy}\end{array}\right\}
\end{equation*}
Furthermore, the orbits of the Lagrangians $\Lambda_\tau$ under the symplectic mapping class group of $\textup{Bl}_5 \mathbb{C}\mathbb{P}^2$ give all real Lagrangians. Together with Corollary \ref{cor:inv05case}, this leads to the following.

\begin{theorem}\label{thm:reallags}
If $L=2\mathbb{R}\mathbb{P}^2\subset \textup{Bl}_5 \mathbb{C}\mathbb{P}^2$ is a real Lagrangian then there are exactly four Hamiltonian isotopy classes of Lagrangian spheres in $\textup{Bl}_5 \mathbb{C}\mathbb{P}^2$ that can be displaced from $L$. Real Lagrangians in $\textup{Bl}_5 \mathbb{C}\mathbb{P}^2$ of types $4\mathbb{R}\mathbb{P}^2$ and $6\mathbb{R}\mathbb{P}^2$ intersect every Lagrangian sphere in $\textup{Bl}_5 \mathbb{C}\mathbb{P}^2$.
\end{theorem}

\begin{figure}[t]
      \centering
  \includegraphics[scale=0.4]{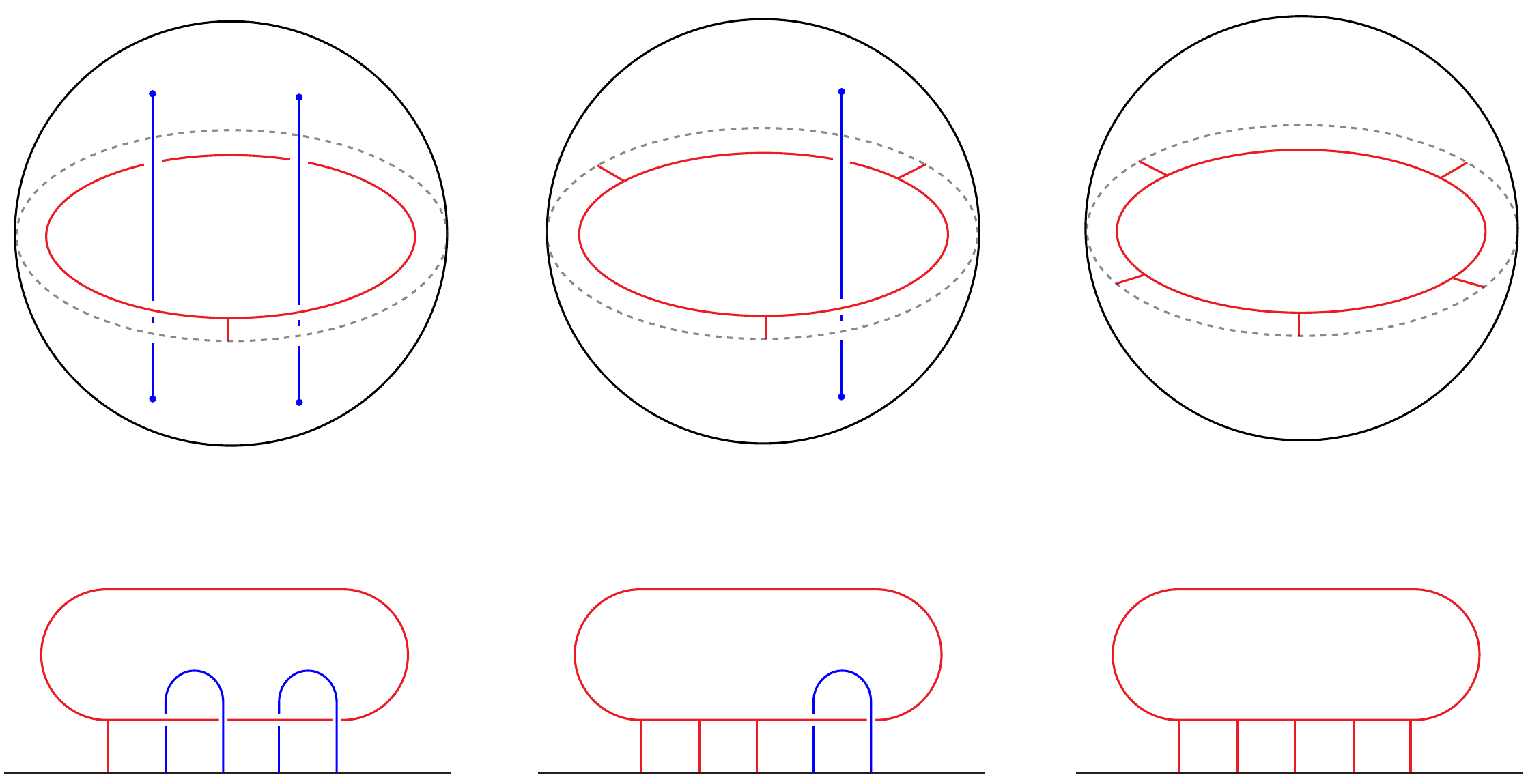}
  \vspace{0.3cm}
  \caption{\small In the top row are shown the webs $(Y_\tau,K_\tau)$ associated to the three different types of orientation-reversing involutions of $\Sigma_{0,5}$. In each case, $Y_\tau$ is a $3$-ball. In the bottom row, the same webs, from a different viewpoint. The associated Lagrangians $\Lambda_\tau$, from left to right, are diffeomorphic to $2\mathbb{R}\mathbb{P}^2$, $4\mathbb{R}\mathbb{P}^2$ and $6\mathbb{R}\mathbb{P}^2$.}
  \label{fig:b5pwebs}
\end{figure}

The methods of this paper also allow us to disinguish, in some cases, the Hamiltonian isotopy classes of the Lagrangians $\Lambda_\tau$ associated to different involutions.

\begin{theorem}\label{thm:many2rps}
    Suppose $\tau$ and $\tau'$ are orientation-reversing involutions of $\Sigma_{0,5}$ which each fix only one point of $\mathcal{P}$, where $\textup{Fix}(\tau)$ and $\textup{Fix}(\tau')$ are not isotopic in $\Sigma_{0,5}$. Then the Lagrangian $2\mathbb{R}\mathbb{P}^2$'s in $\textup{Bl}_5 \mathbb{C}\mathbb{P}^2$ associated to $\tau$ and $\tau'$ are not Hamiltonian isotopic.
\end{theorem}

\noindent As there are infinitely many isotopy classes of simple closed curves in $\Sigma_{0,5}$ which pass through a single point of $\mathcal{P}$ and divide the sphere into two disks with the remaining $4$ marked points equally divided into the two disks, and each such curve can be realized as the fixed point set of an involution $\tau$, we obtain infinitely many Hamiltonian isotopy classes of Lagrangian Klein bottles in $\textup{Bl}_5 \mathbb{C}\mathbb{P}^2$.

\subsection*{Lagrangians in the intersection of two quadrics in $\mathbb{C}\mathbb{P}^5$}

The above methods can also be applied to study Lagrangians in the symplectic manifold
\[
    Q_1\cap Q_2 \subset \mathbb{C}\mathbb{P}^5,
\]
given by the intersection of two generic quadrics $Q_1$ and $Q_2$ in $\mathbb{C}\mathbb{P}^5$ with its anti-canonical symplectic structure. By Newstead \cite{Newstead:M2} and Narasimhan--Ramanan \cite{nr}, this symplectic manifold may be identified with $M_2^{\text{odd}}$, the odd character variety of the genus $2$ surface $\Sigma$, which is the moduli space of flat $SU(2)$ connections on $\Sigma\smallsetminus v$ where $v$ is a finite set of odd points on $\Sigma$ and the flat connections have holonomy $-\text{id}$ around the punctures of $v$. The symplectomorphism type of $M_2^{\text{odd}}$ does not depend on the particular choice of $v$.

In \cite{ds-punctured}, it was shown that there is an injection
\begin{equation*} 
\small
    \left\{ (\gamma,\epsilon )  \mid   \begin{array}{cc} \gamma\subset \Sigma\smallsetminus v \textup{ a simple closed curve, essential }  \\ \textup{  and non-separating in }\Sigma, \text{ and }\; \epsilon\in \{-,+\} \end{array}\right\}/\sim \; \longrightarrow  \left\{ \begin{array}{cc} \textup{Lagrangian spheres in } Q_1\cap Q_2 \\ \textup{ up to Hamiltonian isotopy}\end{array}\right\}
\end{equation*}
where the equivalence relation is as follows: $(\gamma,\epsilon)\sim  (\gamma',\epsilon')$ if and only if $\gamma$ is isotopic to $\gamma'$ by an isotopy that passes transversely through $v$ in $m$ points, where $(-1)^m = \epsilon\epsilon'$. 

Given an orientation-reversing involution $\tau:(\Sigma,v)\to (\Sigma,v)$ of a genus $2$ surface with an odd number of points $v\subset \Sigma$, there is an associated Lagrangian $\Lambda_\tau\subset M_2^\text{odd}$. In \S \ref{sec:quadrics} we provide some analogues of the above results for Lagrangians in $\text{Bl}_5\mathbb{C} \mathbb{P}^2$ in this setting of $ M_2^\text{odd}$. For example:

\begin{theorem}\label{thm:manylens}
    For $i\in\{1,2\}$, let $\tau_i$ be an orientation-reversing involution of $(\Sigma,v)$ where $\Sigma$ has genus $2$ and $|v|$ is odd, with $\textup{Fix}(\tau_i)$ a circle and $\Sigma/\tau_i$ orientable. If $\textup{Fix}(\tau_1)$ and $\textup{Fix}(\tau_2)$ are not isotopic in $\Sigma$, then the Lagrangians $\Lambda_{\tau_1}$ and $\Lambda_{\tau_2}$ in $M_2^\textup{odd}$ are not Hamiltonian isotopic.
\end{theorem}

The diffeomorphism type of the Lagrangians appearing in Theorem \ref{thm:manylens} are determined in \cite{bairdetal} to be the $3$-dimensional lens space $L(4,1)$. As there are infinitely many possibilities for the isotopy classes of $\text{Fix}(\tau_i)$, as an application of Theorem \ref{thm:manylens} we obtain:

\begin{corollary}
There are an infinite number of distinct Hamiltonian isotopy classes of Lagrangian lens spaces $L(4,1)$ embedded inside $ Q_1\cap Q_2 \subset \mathbb{C}\mathbb{P}^5$.
\end{corollary}

\subsubsection*{Outline}

Section \ref{sec:prelim} contains preliminary material and is largely a review of results from \cite{ds-punctured}. Section \ref{sec:antisymplectic} contains the proofs of Theorems \ref{thm:nondisptwoinvs} and \ref{thm:webintro}, and in \S \ref{sec:lagstd} general results are given on the Hamiltonian displaceability of the anti-symplectic fixed point set Lagrangians $\Lambda_\tau$ from the types of Lagrangians studied in \cite{ds-punctured}. These results are applied in \S \ref{sec:nonorientableinb5p2} to the case of Lagrangians in $\textup{Bl}_5 \mathbb{C}\mathbb{P}^2$ to prove Theorem \ref{thm:introcp2blowupfirstresult}, Corollary \ref{cor:inv05case}, and Theorems \ref{thm:reallags} and \ref{thm:many2rps}. Finally, similar applications in the case of the odd character variety of a genus $2$ surface are given in \S \ref{sec:quadrics}.

\subsubsection*{Acknowledgments}

The authors thank Nikolai Saveliev for helpful feedback.

\subsubsection*{AI Disclosure}

During the preparation of this work, the authors completed the mathematical research and initial manuscript without AI. Afterward, the authors used GPT-Astra 6.3 to perform an audit of the completed draft. Minor corrections were then manually implemented by the authors.

\section{Lagrangians and instanton homology for webs} \label{sec:prelim}

In this section we review the relevant material from \cite{ds-punctured}. Consider $(\Sigma,\mathcal{P},v)$, where $\Sigma$ is a closed oriented surface of genus $g$, and $\mathcal{P},v\subset \Sigma$ are disjoint finite subsets. Denote by 
\[
    M(\Sigma,\mathcal{P},v)
\]
the moduli space of flat $SU(2)$ connections on the punctured surface $\Sigma\smallsetminus \mathcal{P}\cup v$ with traceless holonomy around meridional loops of the punctures from $\mathcal{P}$ and holonomy $-\text{id}\in SU(2)$ around meridional loops of the punctures from $v$. By the classical holonomy correspondence, there is an identification of the moduli space $M(\Sigma,\mathcal{P},v)$ with the character variety
\[
    \{ \rho:\pi_1(\Sigma\smallsetminus \mathcal{P}\cup v) \to SU(2) \; \mid \; \text{tr}(\rho(\mu))=0, \; \text{tr}(\rho(\mu'))=-2 \}/\sim
\]
where $\mu$ runs over a set of meridional loops around punctures of $\mathcal{P}$, and $\mu'$ over a set of meridional loops around punctures of $v$. The equivalence relation $\sim$ is conjugation of representations.

Write $n=|\mathcal{P}|$. We say the $(\Sigma,\mathcal{P},v)$ is {\emph{admissible}} if either $n$ is odd, or $n=0$ and $|v|$ is odd. In this case, $M(\Sigma,\mathcal{P},v)$ is a smooth manifold satisfying
\[
    \dim  M(\Sigma,\mathcal{P},v) = 6g + 2n -6,
\]
and it has a natural monotone symplectic form, as we review below. 

As explained in \cite[\S 3.1.1]{ds-punctured}, when $n$ is odd, the symplectomorphism class of $M(\Sigma,\mathcal{P},v)$ depends only on the genus $g$ of $\Sigma$ and $n=|\mathcal{P}|$, and is independent of $v$. In this case we write
\[
    M_{g,n} := M(\Sigma,\mathcal{P},\emptyset).
\]
If $n=0$ and $|v|$ is odd, then the symplectomorphism class of $M(\Sigma,v)=M(\Sigma,\emptyset,v)$ is independent of $v$. For this reason, we sometimes write
\[
    M_g^{\text{odd}} := M(\Sigma, v)
\]
and refer to this moduli space as the {\emph{odd character variety of $\Sigma$}}. In summary, each admissible moduli space $M(\Sigma,\mathcal{P},v)$ is symplectomorphic to one of $M_{g,n}$ or $M_g^{\text{odd}}$.

Let $Y$ be a connected compact oriented $3$-manifold with boundary $\Sigma$. Consider $K\subset Y$, an unoriented embedded compact graph in $Y$ with $K\cap  \partial Y = \mathcal{P}$, whose vertices in the interior of $Y$ are trivalent and whose remaining vertices are univalent ones which meet $\partial Y$ transversely in $\mathcal{P}$. Also consider $w\subset Y$, an unoriented embedded compact $1$-manifold such that $\partial w$ is the disjoint union of $v\subset \Sigma$ and $w\cap \left(K\smallsetminus \partial Y\right)$. We call $(Y,K,w)$ a {\emph{web with boundary $(\Sigma,\mathcal{P},v)$}}. Denote by
\[
    \mathfrak{X}(Y,K,w)
\]
the moduli space of flat $SU(2)$ connections on $Y\smallsetminus K\cup w$ with traceless holonomy around meridional loops of $K$ and holonomy $-\text{id}$ around meridional loops of $w$. Similar to the case of $M(\Sigma,\mathcal{P},v)$, we may identify $\mathfrak{X}(Y,K,w)$ with the character variety
\[
    \{ \rho:\pi_1(Y\smallsetminus K\cup w) \to SU(2) \; \mid \; \text{tr}(\rho(\mu))=0, \; \text{tr}(\rho(\mu'))=-2 \}/\sim
\]
where $\mu$ runs over a set of meridional loops around the punctures of $K$, and $\mu'$ over a set of meridional loops around the punctures of $w$. 

Restriction of flat connections on $(Y,K,w)$ to the boundary induces a map
\[
    \mathfrak{r}: \mathfrak{X}(Y,K,w) \to  M(\Sigma,\mathcal{P},v)
\]
From the character variety viewpoint, this map is induced by precomposing a representation with the homomorphism $\pi_1(\Sigma\smallsetminus \mathcal{P}\cup v)\to \pi_1(Y\smallsetminus K\cup w)$. Assuming $(\Sigma,\mathcal{P},v)$ is admissible, in favorable circumstances $\mathfrak{X}(Y,K,w)$ is a smooth manifold and $\mathfrak{r}$ is a Lagrangian immersion. In general, holonomy perturbations can be used to perturb the flatness equation defining $\mathfrak{X}(Y,K,w)$ to achieve this, see \cite{ds-punctured}. In this paper, we work exclusively with webs for which $\mathfrak{r}$ is a smooth Lagrangian immersion, and do not require perturbations.

Suppose $(Y,K,w)$ is a {\emph{closed}} web, meaning that $Y$ is a closed $3$-manifold. We say that $(Y,K,w)$ is {\emph{admissible}} if there is an embedding of triples 
\[
    (\Sigma,\mathcal{P},v)\subset (Y,K,w)
\]
where $(\Sigma,\mathcal{P},v)$ is admissible. Here we assume that $\Sigma\subset Y$ misses the vertices of $K$, that $\mathcal{P}$ is the transverse intersection of $\Sigma\cap K$, and $v$ is the transverse intersection $\Sigma\cap w$. Observe that if $K$ has at least one vertex, then $(Y,K,w)$ is admissible, as the boundary of a small ball around a trivalent vertex is a sphere with $|\mathcal{P}|=3$, which is an admissible surface. Given a closed admissible web $(Y,K,w)$, Kronheimer and Mrowka \cite{km-tait} constructed
\[
    I(Y,K,w) = I^w ( Y,K),
\]
the instanton Floer web homology of $(Y,K,w)$, which is a vector space over $\mathbb{F}_2=\Z/2$. The chain complex of $I(Y,K,w)$ is generated by the free $\F_2$-vector space generated by $\mathfrak{X}(Y,K,w)$ in the case that this flat moduli space is cut out transversely, and otherwise is generated by a perturbed version of this; the differential involves counting $SU(2)$ (perturbed) instantons on $Y\times \R$ with prescribed singularities along $K\times \R$, and with bundle data determined by $w\times \R$.

Given web triples $(Y_1,K_1,w_1)$ and $(Y_2,K_2,w_2)$ each with boundary $(\Sigma,\mathcal{P},v)$, we can glue them along their boundaries (reversing the orientation of $Y_2$, say) to form the closed web
\begin{equation}\label{eq:decomp1}
    (Y,K,w) = (Y_1,K_1,w_1)\cup_{(\Sigma,\mathcal{P},v)} (Y_2,K_2,w_2).
\end{equation}
Suppose $(\Sigma,\mathcal{P},v)$ is admissible, and also that $\mathfrak{r}_i:\Lambda_i\to M(\Sigma,\mathcal{P},v)$ are smooth Lagrangian immersion where $\Lambda_i :=\mathfrak{X}(Y_i,K_i,w_i)$.  A variation of the Atiyah--Floer conjecture \cite{atiyah-newinvs} proved in \cite{dfl}, adapted to the current setting, is that there should be an isomorphism
\[
    \text{HF}(\Lambda_1,\Lambda_2) \cong I(Y,K,w),
\]
where the left hand side is Lagrangian Floer homology. Inspired by this, but without the need of proving the full strength of this conjecture, the work \cite{ds-punctured} uses instanton homology to give constraints on the displacement problem for the Lagrangians, as we next explain.

Given immersed Lagrangians $\mathfrak{r}_i:\Lambda_i\to X$ in a symplectic manifold $X$, write $\Lambda_1 \times_X \Lambda_2$ for the fiber product of $\mathfrak{r}_1$ and $\mathfrak{r}_2$. Let $\text{Ham}(X)$ be the Hamiltonian diffeomorphism group of $X$. Define 
\[
    \mathfrak{n}(\Lambda_1,\Lambda_2) = \textup{min}\{ |\Lambda_1 \times_X \phi(\Lambda_2)| \;\; \mid \;\; \phi\in \text{Ham}(X), \;\; \Lambda_1 \pitchfork \phi(\Lambda_2) \}
\]
The last condition is shorthand for $\mathfrak{r}_1$ and $\phi\circ \mathfrak{r}_2$ being transverse. In particular, the two immersions can be displaced by a Hamiltonian isotopy if and only if $\mathfrak{n}(\Lambda_1,\Lambda_2)=0$.

\begin{theorem}\label{thm:lagineq}
    For $i\in \{1,2\}$, suppose $(Y_i,K_i,w_i)$ is a web with admissible boundary as in \eqref{eq:decomp1}, and assume $\mathfrak{r}_i:\Lambda_i\to  M(\Sigma,\mathcal{P},v)$ is a smooth Lagrangian immersion where $\Lambda_i=\mathfrak{X}(Y_i,K_i,w_i)$. Then 
    \[
        \mathfrak{n}(\Lambda_1,\Lambda_2) \geq  \dim_{\mathbb{F}_2} I(Y,K,w).
    \]
    Moreover, if $I(Y,K,w)=0$ then $\mathfrak{n}(\Lambda_1,\Lambda_2)=0$.
\end{theorem}

Note that \cite[Theorem 1.8]{ds-punctured} is stated for instanton homology of links, but the above result for webs follows from the same arguments, see in particular \cite[\S 4.4.1]{ds-punctured}.

The next result essentially follows from \cite[Theorem 1.9]{ds-punctured}, see also \cite[\S 7]{km-tait}. 

\begin{theorem}\label{thm:detection}
    Given a closed admissible web $(Y,K,w)$, the instanton homology $I(Y,K,w)$ vanishes if and only if there is an embedded $2$-sphere $S\subset Y$ such that either
    \begin{itemize}
        \item[(i)] $S$ intersects a single edge of $K$ transversely in one point, or
        \item[(ii)] $S$ is disjoint from $K$ and has odd homological pairing with $w$.
    \end{itemize}
\end{theorem}

\begin{proof}
    If a $2$-sphere as in the statement exists, then $\mathfrak{X}(Y,K,w)$ is empty, as shown by inspecting the restriction of any such flat connection to the sphere $S$. Then $I(Y,K,w)=0$, as its chain complex is generated by $\mathfrak{X}(Y,K,w)$ in this case. It remains to argue that if $I(Y,K,w)=0$ then such a $2$-sphere as in the theorem statement exists.

    We recall a construction from \cite[\S 7]{km-tait}. For each vertex $x$ of $K$, choose a small open $3$-ball $B_x\subset Y$ that intersects $K$ in a standard Y-shaped graph and misses $w$. In particular, $K\cap \partial B_x$ is $3$ points. Also arrange that the balls chosen for distinct vertices are disjoint. Let $Y'$ be obtained from $Y$ by cutting out the balls $B_x$ from $Y$ and gluing the resulting 2-sphere boundary components in pairs. Choosing these identifications so that the $3$-points of $K$ on each $2$-sphere are matched up, we also obtain a link $K'\subset Y'$. Denote by $w'\subset Y'$ the copy of $w$ carried along in $Y'$. In this way from the web $(Y,K,w)$ we obtain an admissible triple $(Y',K',w')$ where $K'$ is a link.

    By an excision argument (see \cite{km-tait}), $I(Y,K,w)=0$ implies $I(Y',K',w')=0$. By \cite[Theorem 1.9]{ds-punctured}, if $I(Y',K',w')=0$ then there is a $2$-sphere $S'\subset Y'$ such that either (i') $S'$ intersects $K'$ transversely in one point, or (ii') $S'$ has odd pairing with $w'$ and $S'\cap K'=\emptyset$.  

    Denote by $Z$ the union of the $2$-spheres in $Y'$ which are formed by gluing up the spheres $\partial B_x$. Suppose $S'\subset Y'$ is a $2$-sphere of one of the types (i') or (ii'), and that it intersects $Z$ transversely with $S'\cap Z$ disjoint from $K'$, and among all such spheres, the number of components in $S'\cap Z$ is minimal. If $S'\cap Z$ contains a circle, then it contains a circle which bounds a disk in $Z$ which either misses $K'$ or intersects $K'$ in one point. Surgery of $S'$ along such a disk produces two spheres, one of which is still of either type (i') or (ii'), contradicting the minimality assumption. Thus $S'\cap Z$ is empty. But then $S'$ defines a sphere in $Y$ which is either type (i) or (ii), completing the proof.
\end{proof}

Consequently, given a decomposition as in \eqref{eq:decomp1} with associated smooth Lagrangian immersions $\mathfrak{r}_i:\Lambda_i\to M(\Sigma,\mathcal{P},v)$, if $Y$ has no embedded $2$-spheres of type (i) or (ii) above, then $\mathfrak{n}(\Lambda_1,\Lambda_2)>0$. In particular, $\Lambda_1$ and $\Lambda_2$ are non-displaceable by Hamiltonian isotopy.

Let $(Y,K,w)$ be a web with boundary $(\Sigma,\mathcal{P},v)$. We say that $(Y,K,w)$ is a {\emph{rigid}} web if 
    \begin{enumerate}[label=(\Roman*)]
        \item \label{eq:rigidity1} there are no $2$-spheres $S\subset Y$ which intersect an edge of $K$ transversely in one point, 
        \item \label{eq:rigidity2} there are no $2$-spheres $S\subset Y$ which miss $K$ and have odd pairing with $w$, and
        \item \label{eq:rigidity3} the homomorphism $\pi_1(\Sigma\smallsetminus \mathcal{P})\to \pi_1(Y\smallsetminus K)$ is injective.
    \end{enumerate}

\begin{prop}\label{prop:rigid}
    Suppose in the decomposition \eqref{eq:decomp1} that $(Y_1,K_1,w_1)$ and $(Y_2,K_2,w_2)$ are both rigid webs with associated immersed Lagrangians $\Lambda_1$ and $\Lambda_2$ in $M(\Sigma,\mathcal{P},v)$. Then $\Lambda_1$ and $\Lambda_2$ are non-displaceable by Hamiltonian isotopy.
\end{prop}

\begin{proof}
    By Theorem \ref{thm:detection} we must exclude the possibility of an embedded sphere $S\subset Y$ that either (i) intersects $K$ transversely in one point or (ii) misses $K$ and pairs oddly with $w$. Let $S\subset Y$ be a sphere of type (i) or (ii) that is transverse to $\Sigma $ and disjoint from $\mathcal{P}\cup v$ and has the minimal number of components in $S\cap \Sigma$ among all such spheres satisfying either (i) or (ii).

    If $S\cap \Sigma$ were empty, then $S$ would be a sphere in one of $Y_1$ or $Y_2$, which violates property \ref{eq:rigidity1} or \ref{eq:rigidity2} of the rigidity assumption on $(Y_i,K_i,w_i)$. Thus $S\cap \Sigma$ is non-empty. 
    
    The complement $S\smallsetminus S\cap\Sigma$ is a union of connected surfaces, the closures of which are planar surfaces $S_1,\ldots, S_m$ with $\partial S_j\subset \Sigma$. As $S\cap\Sigma$ is non-empty, $m\geq 2$. Moreover, as the $S_j$ glue to give the $2$-sphere $S$, at least two of the $S_j$ are disks. Since $S$ intersects $K$ in at most one point, at least one $S_j$ is a disk disjoint from $K$. Without loss of generality, we may assume this disk is $S_1$ and that it is in $Y_1$. By property \ref{eq:rigidity3} of the rigidity assumption on $(Y_1,K_1,w_1)$, $\partial S_1$ bounds a disk $D_1$ in $\Sigma\smallsetminus \mathcal{P}$. Surgery of $S$ along $D_1$ produces two new spheres in $Y$, both having fewer components of intersection with $\Sigma$ than does $S$, and one of which still satisfies (i) or (ii). This contradicts the minimality assumption, and thus no such sphere $S$ exists.
\end{proof}

The ridity condition that appears in the above proposition should be compared to the following criterion, which follows from the proof of Proposition 4.1 in \cite{ds-punctured}:

\begin{prop}\label{prop:pi1surjcondition}
    Suppose $(Y,K,w)$ is a web with admissible boundary $(\Sigma,\mathcal{P},v)$ and suppose that
    \begin{equation}\label{eq:incpi1hom}
        \pi_1(\Sigma\smallsetminus \mathcal{P})\to \pi_1(Y\smallsetminus K)
    \end{equation}
    is surjective. Then $\mathfrak{X}(Y,K,w)$ is smoothly embedded Lagrangian in $M(\Sigma,\mathcal{P},v)$.
\end{prop}

\noindent We observe that the injectivity and the surjectivity of the homomorphism \eqref{eq:incpi1hom} may be viewed as competing conditions, in that the former is related to strong non-displacement results, while the latter guarantees the Lagrangian is embedded.

\section{Anti-symplectic involutions and Lagrangians from webs}

In this section we study Lagrangians in $M(\Sigma,\mathcal{P},v)$ induced by orientation-reversing involutions of the underlying surface. Theorem \ref{thm:weblag} identifies these Lagrangians in terms of the character varieties of webs, and implies Theorem \ref{thm:webintro}, while Theorem \ref{thm:displacementweb} shows that pairs of these Lagrangians cannot be displaced by Hamiltonian isotopy, implying Theorem \ref{thm:nondisptwoinvs}. In \S \ref{sec:lagstd}, we study the relationship between the Lagrangians in $M(\Sigma,\mathcal{P},v)$ induced by orientation-reversing involutions and the Lagrangians from handlebodies studied in \cite{ds-punctured}.

\subsection{Anti-symplectic involutions on the moduli space}\label{sec:antisymplectic}

Let $(\Sigma, \mathcal{P}, v)$ be an admissible surface and suppose $\tau:(\Sigma, \mathcal{P}, v) \to (\Sigma, \mathcal{P}, v)$ is an involution which is orientation-reversing on $\Sigma$. Then we have an induced involution
\[
    \tau^\ast: M(\Sigma, \mathcal{P}, v)\to M(\Sigma, \mathcal{P}, v)
\]
One description of $\tau^\ast$ is as follows. So long as the fundamental group of the punctured surface is defined with respect to a basepoint that is fixed by $\tau$, there is an involution of $\pi_1(\Sigma\smallsetminus  \mathcal{P}\cup v)$ induced by $\tau$, which we denote by $\tau_\ast$. Interpreting $M(\Sigma, \mathcal{P}, v)$ as conjugacy classes of certain homomorphisms $\rho:\pi_1(\Sigma\smallsetminus  \mathcal{P}\cup v)\to SU(2)$, we have $\tau^\ast(\rho) = \rho\circ \tau_\ast$. This interpretation makes it clear that $\tau^\ast$ depends only on the isotopy class of $\tau$.

Another description of $\tau^\ast$ is as follows. Viewing elements of $M(\Sigma, \mathcal{P}, v)$ as gauge equivalence classes $[A]$ of flat $SU(2)$ connections $A$ on the trivial $SU(2)$ bundle over $\Sigma\smallsetminus\mathcal{P}\cup v$ which have traceless holonomy around meridional loops of the points in $\mathcal{P}$ and $-\text{id}$ holonomy around meridional loops of the points in $v$. We extend $\tau$ to act on the trivial $SU(2)$ bundle over $\Sigma\smallsetminus \mathcal{P}\cup v$ in the obvious way, and with this understood $\tau^\ast[A]$ is simply the pullback connection.

We verify that $\tau^\ast$ is anti-symplectic via the second viewpoint. The tangent space of $M(\Sigma, \mathcal{P}, v)$ at $[A]$ may be identified as follows, see \cite{ds-punctured}. Identify a neighborhood of $\mathcal{P}\cup v$ in $\Sigma$ with a union of disks $D^2\times (\mathcal{P}\cup v)$. We may gauge transform $A$ so that it is a $1$-form on $\Sigma\smallsetminus \mathcal{P}\cup v$ with values in $\mathfrak{g}=\mathfrak{s}\mathfrak{u}(2)$ such that its restriction to a sufficiently small neighborhood of $p$ in $D^2\times \{p\}$ is 
\[
   \frac{1}{4} \left[ \begin{array}{cc} i & 0 \\ 0 & - i \end{array}\right]d\theta \; \textup{  if  } \; p\in \mathcal{P}, \qquad   \frac{1}{2}\left[ \begin{array}{cc} i & 0 \\ 0 & - i \end{array}\right]d\theta \; \textup{  if  } \; p\in v.
\]
The relevant gauge transformations are those of the trivial $SU(2)$ bundle over $\Sigma\smallsetminus \mathcal{P}\cup v$ that stabilize the given expressions of the connections in the neighborhoods above. Thus a gauge transformation restricts over $D^2\times \{p\}$ to a constant diagonal matrix in $SU(2)$ if $p\in \mathcal{P}$, and to a function $\text{diag}(e^{i\theta/2},e^{-i\theta/2}) u_p \text{diag}(e^{-i\theta/2},e^{i\theta/2})$ if $p\in v$, where $u_p\in SU(2)$ is constant.

Define $\widetilde{\Omega}^0(\mathfrak{g})$ to be the $\mathfrak{g}$-valued $0$-forms on $\Sigma\smallsetminus \mathcal{P}\cup v$ such that the restriction to a sufficiently small neighborhood of $p\in \mathcal{P}$ in the disk neighborhood $D^2\times \{p\}$ is diagonal and constant, and similarly the restriction for $p\in v$ near the puncture is $\text{diag}(e^{i\theta/2},e^{-i\theta/2}) \zeta_p \text{diag}(e^{-i\theta/2},e^{i\theta/2})$ for some $\zeta_p\in \mathfrak{g}$. Write $\Omega^i_c(\mathfrak{g})$ for the $\mathfrak{g}$-valued $i$-forms on $\Sigma\smallsetminus \mathcal{P}\cup v$ with compact support. Then the deformation complex for $A$ is given by the twisted de Rham complex
\[
                \begin{tikzcd}
                0\arrow[r] &\widetilde \Omega^0(\frak{g})\arrow[r, "d_{A}"] & 
                  \Omega^1_c(\frak{g}) \arrow[r, "d_{A}"] &   \Omega^2_c(\frak{g})\arrow[r]&0
            \end{tikzcd}
\]
and the tangent space of $[A]$ in $M(\Sigma, \mathcal{P}, v)$ is equal to its first cohomology group $H_A^1$.

With this setup, the Atiyah--Bott symplectic form on $M(\Sigma, \mathcal{P}, v)$ is given by
\[
    \omega(\alpha,\beta) = -\frac{1}{4 \pi^2} \int_{\Sigma} \text{tr}(\alpha\wedge \beta)
\]
where $\alpha$, $\beta$ are elements of $ \Omega^1_c(\frak{g})$ representing classes in $H^1_A$. 

To see that $\tau^\ast$ is anti-symplectic, that is $ \tau^\ast\omega=-\omega$, we compute
\[
    ( \tau^\ast\omega) (\alpha,\beta) = -\frac{1}{4 \pi^2} \int_{\Sigma} \text{tr}(  \tau^\ast(\alpha)\wedge \tau^\ast(\beta)) = -\frac{1}{4 \pi^2} \int_{\Sigma} \tau^\ast\text{tr}( \alpha \wedge  \beta ) = - \omega(\alpha,\beta),
\]
the last equality holding because $\tau$ is orientation-reversing.

Following \cite[\S 3.3]{ds-punctured}, we next introduce a homomorphism
\begin{align*}
    H^1(\Sigma\smallsetminus \mathcal{P};\Z/2) &\to \text{Symp}(M(\Sigma,\mathcal{P},v))\\[1mm]
    \eta &\mapsto \phi_\eta
\end{align*}
As $SO(3)$ is the adjoint group of $SU(2)$, connections in $M(\Sigma,\mathcal{P},v)$ are acted on by $SO(3)$ gauge transformations $u:\Sigma\smallsetminus \mathcal{P}\cup v\to SO(3)$ preserving the connections near the punctures. For $\eta\in H^1(\Sigma\smallsetminus \mathcal{P};\Z/2)$ choose a properly embedded $1$-manifold $\gamma\subset \Sigma \smallsetminus \text{int} D^2\times \mathcal{P}$ which is mod $2$ Poincar\'{e} dual to $\eta$. For a collar neighborhood $[-1,1]\times \gamma_0$ of an arc or circle component $\gamma_0$ of $\gamma$ define $u$ by $u(t,x) = c(t)$ where $c:[-1,1]\to SO(2)$ is an essential loop in $SO(2)\subset SO(3)$ with $c(\pm 1)  = \text{id}$. Extend $u$ to the rest of $\Sigma \smallsetminus \text{int}D^2\times \mathcal{P}$ by the identity, and then over the punctured disks. Given $[A]\in M(\Sigma,\mathcal{P},v)$, the connection $u A$ may not be in the form near the punctures described above, but this can be corrected by applying a further $SU(2)$ gauge transformation. The symplectomorphism $\phi_\eta$ is induced by the action of $u$.

There are several other useful descriptions of the symplectomorphisms $\phi_\eta$. For an element $[\rho]\in M(\Sigma,\mathcal{P},v)$ where $\rho:\pi_1(\Sigma\smallsetminus \mathcal{P}\cup v)\to SU(2)$, for all $g\in \pi_1(\Sigma\smallsetminus \mathcal{P}\cup v)$ we have
\[
    \phi_\eta(\rho)(g) = (-1)^{\eta(g)} \rho(g)
\]
There is also a $3$-dimensional interpretation. Let $\gamma$ be an embedded unoriented $1$-manifold in $\Sigma$ satisfying $\gamma\cap \mathcal{P} = \partial \gamma$ and $\gamma\cap v=\emptyset$, and $\eta(g) = \gamma\cdot g$ for all $g\in H_1(\Sigma\smallsetminus \mathcal{P};\Z/2)$. Then the web $(I\times \Sigma, I\times \mathcal{P},I\times v\cup \{0\} \times \gamma)$ is admissible. Restriction to the two boundary components $\{\pm 1\}\times (\Sigma, \mathcal{P},v)$ induces a correspondence of character varieties
\begin{equation*}
\begin{tikzcd}[column sep=small, row sep=large]
& \mathfrak{X}(I\times \Sigma, I\times \mathcal{P},I\times v\cup \{0\} \times \gamma) \arrow[dl, "\mathfrak{r}_-"'] \arrow[dr, "\mathfrak{r}_+"] & \\
M(\Sigma, \mathcal{P},v) & & M(\Sigma, \mathcal{P},v)
\end{tikzcd}
\end{equation*} 
Then, as can be seen from the proof in \cite[Proposition 4.3]{ds-punctured}, $\mathfrak{r}_\pm$ are diffeomorphisms and
\begin{equation}\label{eq:phietacorr}
    \phi_\eta = \mathfrak{r}_+ \circ \mathfrak{r}_-^{-1}. 
\end{equation}
Below we also write $\phi_\gamma$ for $\phi_\eta$ when $\gamma$ is a $1$-manifold which is mod $2$ Poincar\'{e} dual to $\eta$.

We now define the Lagrangian $\Lambda_\tau\subset M(\Sigma,\mathcal{P},v)$ associated to a given orientation-reversing involution $\tau$ of $(\Sigma,\mathcal{P},v)$. We have an anti-symplectic involution defined by
\[
    \tau^\ast \circ \phi_{  \textup{Fix}(\tau)}: M(\Sigma,\mathcal{P},v) \to M(\Sigma,\mathcal{P},v)
\]
where $\textup{Fix}(\tau)$ is viewed as an unoriented $1$-manifold in $\Sigma \smallsetminus \text{int} D^2\times \mathcal{P}$. As any fixed point set of an anti-symplectic involution on a symplectic manifold is a Lagrangian, setting
\[
    \Lambda_\tau:=  \textup{Fix}(\tau^\ast \circ \phi_{  \textup{Fix}(\tau)}) \subset M(\Sigma, \mathcal{P}, v).
\]
gives a smoothly embedded Lagrangian in the moduli space. Recall that an orientation-reversing involution is one of two types: either $\Sigma\smallsetminus \text{Fix}(\tau)$ is disconnected (in which case $\Sigma/\tau$ is orientable) or connected (in which case $\Sigma/\tau$ is non-orientable). In the case that $\Sigma\smallsetminus  \text{Fix}(\tau)$ is disconnected, $\text{Fix}(\tau)$ is nullhomologous in $\Sigma$, and thus $\phi_{  \textup{Fix}(\tau)} = \text{id}$. In conclusion:
\[
    \Sigma\smallsetminus \text{Fix}(\tau) \textup{   disconnected } \;\; \implies \;\; \Lambda_\tau =  \textup{Fix}(\tau^\ast).
\]

\subsection{Double branched covers of webs}\label{subsec:doublebranched}

Let $(Y,K,w)$ be a web triple, and suppose there is a double branched covering
\[
    \pi:(\widetilde Y, \widetilde K, \widetilde w)\to (Y,K,w),
\]
meaning that $\pi$ is a smooth map of triples with $\pi:\widetilde Y\to Y$ a double branched covering such that the branch locus $\widetilde L\subset \widetilde w$ maps bijectively to a link $L\subset K$. In particular, $\pi$ restricts to double coverings of $\widetilde K \smallsetminus \widetilde L$ and $\widetilde w\smallsetminus \widetilde L$ over $K\smallsetminus L$ and $w\smallsetminus L$ respectively.

\begin{figure}[t]
\small
    \labellist
      \pinlabel{$\widetilde L$} at -5 20
      \pinlabel{$\widetilde K$} at 76 140
     \pinlabel{$\widetilde w\smallsetminus \widetilde L$} at 27 110
     \pinlabel{$ L$} at 265 20
      \pinlabel{$K\smallsetminus L$} at 337 140
     \pinlabel{$w$} at 300 105
    \endlabellist
      \centering
  \includegraphics[scale=0.75]{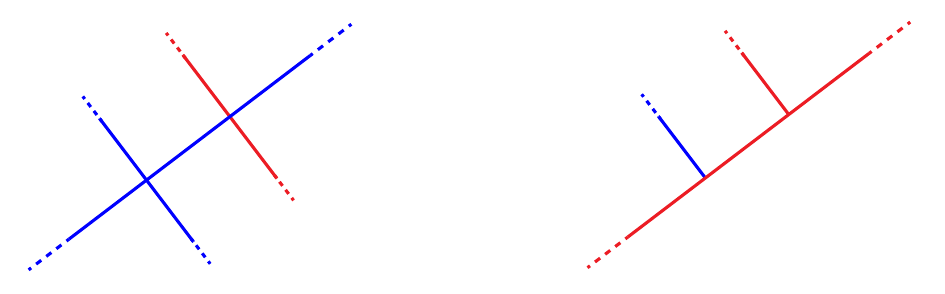}
  \caption{\small Local model for how $(\widetilde Y, \widetilde K,\widetilde w)$, on the left, is a double branched cover over $(Y,K,w)$, on the right. The branch locus $\widetilde L$ in $\widetilde Y$ is subset of $\widetilde w$, and is sent to the branch locus $L$ in $Y$ which is a subset of $K$.}
  \label{fig:branched}
\end{figure}

Note that under such assumptions $(\widetilde Y, \widetilde K, \widetilde w)$ may no longer be a web triple in the sense that we defined earlier, because $\widetilde K\cup \widetilde w$ may have $4$-valent vertices, where either the four edges are all from $\widetilde w$, or a pair of edges is from $\widetilde w$ and a pair from $\widetilde K$. See Figure \ref{fig:branched}. This causes no issues, as $(\widetilde Y,\widetilde K)$ is a web in the usual sense, and the data of $\widetilde w$, as far as the constructions of the character varieties and instanton homology are concerned, is mod 2 homological in nature. In particular, all constructions and results from \S \ref{sec:prelim} carry over for $(\widetilde Y, \widetilde K, \widetilde w)$ without change.

The double covering $\pi$ induces a map of character varieties
\[
\pi^\ast: \mathfrak{X}(Y,K,w)\to \mathfrak{X}(\widetilde Y,\widetilde K,\widetilde w).
\]
To see this, let $[A]$ be a flat connection in $\mathfrak{X}(Y,K,w)$. A meridian $\mu$ around $K\smallsetminus L$ has $\pi^{-1}(\mu)$ equal to two meridians of $\widetilde K \smallsetminus \widetilde L$, each mapping diffeomorphically to $\mu$. Thus the holonomy of $[\pi^\ast A]$ around these two loops must be traceless, just as for $[A]$ around $\mu$. A similar comment holds for the $-\text{id}$ holonomy condition on meridians of $w\smallsetminus L$ lifting to $\widetilde w \smallsetminus \widetilde L$. On the other hand, $[A]$ has traceless holonomy around a meridional loop $\mu$ around $L$, and $\widetilde \mu =\pi^{-1}(\mu)$ is a meridian around $\widetilde L$ with $\widetilde \mu\to \mu$ a non-trivial double covering, so the holonomy of $[\pi^\ast A]$ around $\widetilde \mu$ is the square of the traceless holonomy of $[A]$ around $\mu$, which is $-\text{id}$.

Denote by $\widetilde \tau$ the covering involution of $\widetilde Y$. Then there is an induced involution
\[
    \widetilde \tau^\ast:\mathfrak{X}(\widetilde Y,\widetilde K,\widetilde w)\to \mathfrak{X}(\widetilde Y,\widetilde K,\widetilde w)
\]
by pullback of connections via $\widetilde \tau$. To describe $\widetilde\tau^\ast$ via representations, write $\widetilde Y_0=\widetilde Y\smallsetminus \widetilde K\cup \widetilde w$ and $Y_0=Y\smallsetminus K\cup  w$. Then $\pi$ gives a double covering $\widetilde Y_0\to Y_0$. Write $\widetilde G= \pi_1(\widetilde Y_0)$ and $G= \pi_1(Y_0)$ for some basepoints $\widetilde y_0\in \widetilde Y_0$ and $\pi(\widetilde y_0)\in Y_0$. We have a short exact sequence
    \begin{equation*}
\begin{tikzcd}
1  \arrow[r]& \widetilde G  \arrow[r, "\pi_\ast"]& G \arrow[r, "\phi"] &  \Z/2  \arrow[r]& 1 
\end{tikzcd}
\end{equation*}
where $\phi$ maps loops representing meridians around $L$ to $1\in \Z/2$. Let $\mu\in G$ be such a loop, so that $\phi(\mu)=1$. Then the automorphism of $\widetilde G$ corresponding to the Deck transformation $\widetilde \tau$ is the automorphism which is conjugation by $\mu$. Thus for all $\widetilde g\in \widetilde G$, we have
\begin{equation} \label{eq:tauactionrepviewpoint}
    (\widetilde \tau^\ast \widetilde\rho)(\widetilde g) = \widetilde\rho(\mu \widetilde  g\mu^{-1} ).
\end{equation}
The choice of meridian $\mu$ may be replaced by any of its conjugates in $G$, and making such a change turns $\widetilde \tau^\ast \widetilde\rho$ into a conjugate representation.

The following result and its proof is similar to some of what appears in \cite{saveliev-poudel}.

\begin{prop}\label{prop:branchedcovercharvarietydesc}
 Suppose the web $(\widetilde Y, \widetilde K, \widetilde w)$ is a double branched covering of $(Y,K,w)$ as above, with both webs admissible. Suppose that either $L$ contains a trivalent vertex of $K$, or some component of $L$ contains an odd number of endpoints from $w$. Then 
 \[
    \pi^\ast: \mathfrak{X}(Y,K,w)\to \mathfrak{X}(\widetilde Y,\widetilde K,\widetilde w)
\]
is a two-to-one map whose image is equal to $\textup{Fix}(\widetilde \tau^\ast)$.
\end{prop}

\begin{proof}
   We may view $\widetilde G$ as a subgroup of $G$ via the inclusion $\pi_\ast$. Then $\pi^\ast$ is simply restriction of representations to $\widetilde G$. Suppose $[\rho],[\rho']\in \mathfrak{X}(Y,K,w)$ are classes represented by homomorphisms $\rho,\rho':G\to SU(2)$, and $\pi^\ast [\rho]=\pi^\ast[\rho']$. Then after a conjugation we may assume that $\rho|_{\widetilde G}$ and $\rho'|_{\widetilde G}$ are equal. Given any $\widetilde g \in \widetilde G$, since $\widetilde G$ is normal in $G$ we have $\mu \widetilde g \mu^{-1}\in \widetilde G$. Thus
\[
    \rho(\mu)\rho(\widetilde g) \rho(\mu^{-1}) = \rho (\mu \widetilde g \mu^{-1}) =\rho'(\mu \widetilde g \mu^{-1}) = \rho'(\mu)\rho'(\widetilde g) \rho'(\mu^{-1})
\]
which, given that $\rho(\widetilde g)=\rho'(\widetilde g)$, leads to the following, for all $\widetilde g\in \widetilde G$:
\[
   u\rho(\widetilde g)u^{-1}= \rho(\widetilde g), \quad u=\rho'(\mu)^{-1}\rho(\mu).
\]
Since $(\widetilde Y,\widetilde K,\widetilde w)$ is admissible, $\rho|_{\widetilde G}$ is irreducible, and this implies that $u=\epsilon\cdot \text{id}$ for some sign $\epsilon\in \{-1,1\}$, giving $\rho(\mu)=\epsilon \rho'(\mu)$. From this it follows that for all $g\in G$ we have
\[
    \rho'(g) = \epsilon^{\phi(g)} \rho(g).
\]
If $\epsilon=-1$, $\rho$ and $\rho'$ represent different classes in $\mathfrak{X}(Y,K,w)$. Indeed, suppose $u\rho u^{-1} =\rho'$ where $u\in{SU(2)}$. As $\rho|_{\widetilde G}=\rho'|_{\widetilde G}$ is irreducible, $u=\pm 1$, implying $\rho(\mu) = u \rho(\mu) u^{-1} = \rho'(\mu) = - \rho(\mu)$, a contradiction. This establishes that $\pi^\ast$ is a two-to-one map onto its image. 

Finally, we show that $ \textup{Fix}(\widetilde \tau^\ast)= \text{im}(\pi^\ast)$. First note that if $[\widetilde\rho ] \in \text{Fix}(\widetilde \tau^\ast)$, then from \eqref{eq:tauactionrepviewpoint} there is some $u\in SU(2)$ such that for all $\widetilde g\in \widetilde G$ we have
\begin{equation}\label{eq:fixedsetintermsofpi1repproof}
    u\widetilde\rho(\widetilde g)u^{-1} = \widetilde \rho(\mu \widetilde g \mu^{-1} ).
\end{equation}
As $\widetilde \rho(\mu^2)=-1$, two applications of \eqref{eq:fixedsetintermsofpi1repproof} give that $u^2$ stabilizes $\widetilde \rho$ and by irreducibility this implies $u^2=\pm 1$. We claim that $u^2=-1$. Suppose to the contrary that $u^2=1$. Then $u=\pm 1$, implying
\begin{equation}\label{eq:fixedsetintermsofpi1repproof2}
    \widetilde \rho(\mu \widetilde g \mu^{-1}) = \widetilde \rho(\widetilde g )
\end{equation}
for $\widetilde g \in \widetilde G$. Suppose $L$ contains a trivalent vertex of $K$. Let $\mu, \mu',\nu$ be local meridians near this vertex satisfying $\mu\nu\mu'=1$, and such that $\mu $, $\mu'$ are meridians of $L$. Then \eqref{eq:fixedsetintermsofpi1repproof2} implies
\[
    \widetilde \rho((\mu \nu)^2 ) =\widetilde \rho(\mu\nu\mu^{-1})\widetilde \rho(\mu^2) \widetilde \rho(\nu) = \widetilde\rho(\nu)\widetilde \rho(\mu^2) \widetilde \rho(\nu) = - \widetilde \rho(\nu)^2 = 1.
\]
On the other hand, $(\mu')^2 = (\mu\nu)^{-2}$ and $\widetilde \rho$ must send this element to $-1$, contradiction. Thus, $L$ does not contain a trivalent vertex of $K$, but by our hypotheses must contain some component with an odd number of endpoints from $w$. The boundary of a tubular neighborhood of this component of $L$ is a torus with an odd number of punctures from $w$. Choose a meridian $\mu$ and longitude $\widetilde g\in \widetilde G$ of this torus such that $[\mu,\widetilde g]$ is the boundary of a disk containing all the punctures. Then 
\[
    \widetilde \rho([\mu,\widetilde g]) = -1
\]
because of the odd number of punctures in the disk; indeed $[\mu,\widetilde g]$ is the product of an odd number of meridians around the punctures, each having a $-1$ condition. The computation $ \widetilde \rho([\mu,\widetilde g]) = -1$ contradicts \eqref{eq:fixedsetintermsofpi1repproof2}. Thus $u^2=-1$, as claimed. Setting $\rho(\widetilde g)=\widetilde\rho(\widetilde g)$ for $\widetilde g\in \widetilde G$ and $\rho(\mu)=u$ defines a representation $\rho:G\to SU(2)$ inducing an element of $\mathfrak{X}(Y,K,w)$ such that $\pi^\ast \rho = \widetilde \rho$. 

Conversely, given $[\rho]\in\mathfrak{X}(Y,K,w)$ and writing $\widetilde \rho = \rho|_{\widetilde G}$, the relation \eqref{eq:fixedsetintermsofpi1repproof} shows that $\pi^\ast [ \rho]$ is in $\text{Fix}(\widetilde \tau^\ast)$ upon setting $u=\rho(\mu)$. That the appropriate $-\text{id}$ and traceless holonomy conditions are satisfied in these correspondences is easily verified in the same way as for the discussion of the pullback map $\pi^\ast$ earlier in this section.
\end{proof}

As pointed out by Nikolai Saveliev, in Proposition \ref{prop:branchedcovercharvarietydesc} the admissibility assumption on $(\widetilde Y, \widetilde K, \widetilde w)$ can be dropped, and the cocnlusion that the image of $\pi^\ast$ is equal to $\text{Fix}(\widetilde \tau^\ast)$ still holds, except that $\pi^\ast$ is now only two-to-one over irreducible characters and is one-to-one over abelian characters. The proof is essentially the same as that of Proposition 7.7 in \cite{lrs}.

\begin{prop}\label{prop:branchednonvanishing}
 Suppose $(Y,K,w)$ and $(\widetilde Y, \widetilde K, \widetilde w)$ are closed admissible webs. Then
 \[
    I(Y,K,w) = 0 \qquad \Leftrightarrow \qquad I(\widetilde Y, \widetilde K, \widetilde w)= 0.
 \]
 \end{prop}

 \begin{proof}
        By Theorem \ref{thm:detection}, if $I(Y,K,w)=0$, then there is an embedded sphere $S\subset Y$ that either intersects an edge of $K$ transversely in one point, or misses $K$ and has odd homological pairing with $w$. Given such a sphere $S$, note that $\pi$ restricts to a double branched covering 
        \[
            \widetilde S = \pi^{-1}(S)\to S.
        \]
        If $S$ intersects the branch locus $L\subset K$ at all, it must be in one point, since $|S\cap K|\leq 1$. In this case, $\widetilde S$ is a double covering of a sphere with one branch point, which is impossible. Thus $S\cap L$ is empty, and $\widetilde S$ is a double covering of $S$. In particular, $\widetilde S$ is a disjoint union
        \[
            \widetilde S = \widetilde S_1 \sqcup \widetilde S_2
        \]
        where each $\widetilde S_i$ maps diffeomorphically to $S$. Moreover, $\widetilde S_i\cap \widetilde w$ and $\widetilde S_i\cap \widetilde K$ map bijectively to $S\cap w$ and $S\cap K$, respectively. Then $I(\widetilde Y, \widetilde K, \widetilde w)=0$ by Theorem \ref{thm:detection}, using either of the spheres $\widetilde S_i$. 
        
        Conversely, if $I(\widetilde Y, \widetilde K, \widetilde w)=0$, then Theorem \ref{thm:detection} implies the existence of an embedded sphere $\widetilde S'\subset \widetilde Y$ that either intersects an edge of $\widetilde K$ transversely in one point, or misses $\widetilde K$ and has odd pairing with $\widetilde w$. By restriction of flat connections to this sphere, we have that $\mathfrak{X}(\widetilde Y, \widetilde K, \widetilde w)$ is empty. The pullback map $\pi^\ast: \mathfrak{X}(Y,K,w)\to \mathfrak{X}(\widetilde Y,\widetilde K,\widetilde w)$ considered above then implies $\mathfrak{X}(Y, K, w)$ is empty, implying the vanishing of $I(Y,K,w)$.
 \end{proof}

\subsection{Webs associated to an orientation-reversing surface involution}\label{sec:constructionofweb}

Let $(\Sigma, \mathcal{P}, v)$ be an admissible surface and $\tau:(\Sigma, \mathcal{P}, v) \to (\Sigma, \mathcal{P}, v)$ an involution which is orientation-reversing on $\Sigma$. Set $I=[-1,1]$ and consider the web
\[
    (\widetilde Y_\tau, \widetilde K_\tau, \widetilde w_\tau ) := (I\times \Sigma, I\times \mathcal{P}, I\times v \cup \{0\}\times \textup{Fix}(\tau))
\]
which has boundary two copies of $(\Sigma, \mathcal{P}, v)$. There is an orientation-preserving involution on this web denoted $\widetilde \tau$ which for $(t,x)\in I\times \Sigma$ is given by
\[
    \widetilde \tau(t,x) = (-t,\tau(x)).
\]
Note that $\textup{Fix}(\widetilde \tau) = \{0\}\times \textup{Fix}(\tau) $. Define the quotient web
\[
    (Y_\tau, K_\tau, w_\tau)
\]
by taking the quotient $Y_\tau = (I\times \Sigma)/\widetilde \tau$, which is an orientable $3$-manifold with quotient map $\pi:I\times \Sigma\to Y_\tau$ a double covering with branch set $\{0\}\times \textup{Fix}(\tau)$, and letting $K_\tau$ and $w_\tau$ be the respective images of $ I\times \mathcal{P}\cup \{0\}\times \textup{Fix}(\tau)$ and $I\times v$ under $\pi$. The two boundary components of $(\widetilde Y_\tau, \widetilde K_\tau, \widetilde w_\tau )$ are identified under the quotient map, so there is an identification
\begin{equation}\label{eq:boundaryidentquotientweb}
    \partial (Y_\tau, K_\tau, w_\tau) = (\Sigma, \mathcal{P}, v)
\end{equation}
induced by the inclusion of $\{1\}\times (\Sigma, \mathcal{P}, v)$ into $(\widetilde Y_\tau, \widetilde K_\tau, \widetilde w_\tau )$ followed by the quotient map.

\begin{theorem} \label{thm:weblag}
    Let $\tau$ be an orientation-reversing involution of an admissible surface $(\Sigma, \mathcal{P}, v)$. Consider the associated web $(Y_\tau,K_\tau,w_\tau)$ with boundary $(\Sigma, \mathcal{P}, v)$ defined above. Then 
    \[
        \mathfrak{r}:\mathfrak{X}(Y_\tau,K_\tau,w_\tau)\to M(\Sigma, \mathcal{P}, v)
    \]
    has image equal to $\Lambda_\tau=\textup{Fix}( \tau^\ast \circ  \phi_{\textup{Fix}(\tau)})\subset M(\Sigma, \mathcal{P}, v)$, and is a double cover onto its image. 
\end{theorem}

\begin{proof}
By the choice of identification \eqref{eq:boundaryidentquotientweb} described above, observe that $\mathfrak{r}$ is equal to the composition 
\begin{equation*}
\begin{tikzcd}
\mathfrak{X}(Y_\tau,K_\tau,w_\tau)  \arrow[r, "\pi^\ast"]& \mathfrak{X}(\widetilde Y_\tau, \widetilde K_\tau, \widetilde w_\tau )\arrow[r, "\mathfrak{r}_+"] & M(\Sigma, \mathcal{P}, v)
\end{tikzcd}
\end{equation*}
By Proposition \ref{prop:branchedcovercharvarietydesc}, $\pi^\ast$ is a two-to-one map onto its image, which is $\text{Fix}(\widetilde \tau^\ast)\subset \mathfrak{X}(\widetilde Y_\tau, \widetilde K_\tau, \widetilde w_\tau )$. Note that the hypotheses of Proposition \ref{prop:branchedcovercharvarietydesc} are satisfied: if $|\mathcal{P}|$ is odd, then $\tau$ fixes a point of $\mathcal{P}$, induced a trivalent vertex on the image of the branch set $\{0\}\times \text{Fix}(\tau)$ in $K_\tau$; and if $\mathcal{P}=\emptyset$ and $|v|$ is odd, some component of $\text{Fix}(\tau)$ has an odd number of points from $v$.

It remains to show that $\mathfrak{r}_+$ maps $\phi_{\text{Fix}(\tau)}$ bijectively to $\Lambda_\tau$.

Recall from \eqref{eq:phietacorr} that the symplectic involution $\phi_{\text{Fix}(\tau)}$ is given by
\[
    \phi_{\text{Fix}(\tau)} = \mathfrak{r}_+  \mathfrak{r}_-^{-1} = \mathfrak{r}_-   \mathfrak{r}_+^{-1}.
\]
Directly from the definitions, we also have the relations
\[
    \mathfrak{r}_\pm   \widetilde\tau^\ast =  \tau^\ast   \mathfrak{r}_\mp .
\]
To see that $\mathfrak{r}_+$ maps $\phi_{\text{Fix}(\tau)}$ into $\Lambda_\tau$, let $[\widetilde A]\in \text{Fix}(\widetilde \tau^\ast) $ and compute 
\[
    \left(\tau^\ast\phi_{\text{Fix}(\tau)} \right) \left( \mathfrak{r}_+[\widetilde A]\right) = \left(\tau^\ast\mathfrak{r}_-  \mathfrak{r}_+^{-1} \right) \left( \mathfrak{r}_+[\widetilde A]\right) = \tau^\ast\mathfrak{r}_- [\widetilde A]  = \mathfrak{r}_+\widetilde \tau^\ast[\widetilde A]  = \mathfrak{r}_+[\widetilde A].
\]
A similar computation shows that if $[A]\in \Lambda_\tau$, then $\mathfrak{r}_+^{-1}[A]$ is fixed by $\widetilde \tau^\ast$. 
\end{proof}

The following result implies Theorem \ref{thm:nondisptwoinvs}. 

\begin{theorem}\label{thm:displacementweb}
    Let $\tau$ and $\tau'$ be orientation-reversing involutions of an admissible surface $(\Sigma,\mathcal{P},v)$ where either the genus of $\Sigma$ is positive or $|\mathcal{P}|>1$. Then the Lagrangians $\Lambda_\tau$ and $\Lambda_{\tau'}$ in $M(\Sigma,\mathcal{P},v)$ cannot be displaced from one another by Hamiltonian isotopy.
\end{theorem}

\begin{proof}
    By Proposition \ref{prop:rigid}, it suffices to show that $(Y_\tau,K_\tau,w_\tau)$ is a rigid web. The argument of Proposition \ref{prop:branchednonvanishing} shows that if there is a sphere $S\subset Y_\tau$ which intersects $K_\tau$ transversely in one point, or misses $K_\tau$ and has $S\cdot w_\tau$ odd, then there is a corresponding sphere in the branched covering 
    \[
        \widetilde S' \subset I\times \Sigma 
    \]
    which either intersects $I\times \mathcal{P}$ transversely in one point, or misses $I\times \mathcal{P}$ and has odd pairing with $I\times v\cup \{0\}\times \text{Fix}(\tau)$. Note that $\widetilde S'$ is mod 2 homologically essential, for it has odd pairing with one of $I\times \mathcal{P}$ or $I\times v\cup \{0\}\times \text{Fix}(\tau)$.  If the genus of $\Sigma$ is positive, then $\pi_2(I\times \Sigma)=\pi_2(\Sigma)=0$ implies $\widetilde S'$ is mod $2$ nullhomologous, a contradiction. Thus $\Sigma$ is a sphere, and $\widetilde S'$ is mod $2$ homologous to the inclusion of $\{0\}\times \Sigma$ into $I\times \Sigma$. In particular, if $\widetilde S'$ intersects $I\times \mathcal{P}$ transversely, the intersection has at least $|\mathcal{P}|$ points, implying $|\mathcal{P}|\leq 1$. In conclusion, if either the genus of $\Sigma$ is positive, or $|\mathcal{P}|> 1$, then there are no such spheres $S\subset Y_\tau$ as above.

    To complete the proof that $(Y_\tau,K_\tau,w_\tau)$ is rigid, we must argue that the homomorphism on fundamental groups induced by the inclusion of the boundary $\Sigma=\partial Y_\tau$ into $Y_\tau$,
    \[
        \pi_1(\Sigma\smallsetminus \mathcal{P}) \to \pi_1(Y_\tau \smallsetminus K_\tau),
    \]
     is an injection. To see this, note that the inclusion $\Sigma\smallsetminus \mathcal{P}\to Y_\tau \smallsetminus K_\tau$ factors as
    \begin{equation*}
\begin{tikzcd}
\{1\}\times ( \Sigma \smallsetminus \mathcal{P} )\arrow[r, "i"]& I \times ( \Sigma \smallsetminus \mathcal{P} )\smallsetminus \{0\}\times \text{Fix}(\tau) \arrow[r, "\pi"] & Y_\tau \smallsetminus K_\tau.
\end{tikzcd} 
\end{equation*}
The projection $p$ from $I \times ( \Sigma \smallsetminus \mathcal{P} )\smallsetminus \{0\}\times \text{Fix}(\tau)$ to $\Sigma\smallsetminus \mathcal{P}$ satisfies $p\circ i = \text{id}$ and thus $i_\ast$ is injective.
Since $\pi$ is a double covering, $\pi_\ast$ is an injection. Thus $\pi_\ast\circ i_\ast$ is an injection.
\end{proof}

For a slightly different proof of Theorem \ref{thm:displacementweb}, glue two copies of $[-1,1]\times \Sigma$ together:
\[
    \widetilde Y := \{-,+\} \times [-1,1]\times \Sigma / \sim
\]
where $\sim$ is generated by $(i,\pm 1,x)\sim (-i,\pm 1,\tau_{\pm}(x))$ for $i\in \{-,+\}$ and $x\in\Sigma$, and we have written $\tau=\tau_-$ and $\tau'=\tau_+$. Define an orientation-preserving involution $\widetilde \tau : \widetilde Y\to \widetilde Y$ by
\[
  \widetilde \tau(i,t,x) = (i,-t,\tau_{i}(x)) 
\]
Let $\widetilde K$ be the glued up copies $\{\pm\} \times [-1,1]\times \mathcal{P}\subset \widetilde Y$ and let $\widetilde w$ be the union of the glued up copies $\{\pm \}\times [-1,1]\times v$ with the two disjoint copies $\{i\}\times \{0\}\times \text{Fix}(\tau_i)$ for $i\in \{-,+\}$. Then $(\widetilde Y,\widetilde K , \widetilde w)$ is a branched double cover, in the sense of \S \ref{subsec:doublebranched}, over the closed web obtained by gluing $(Y_\tau,K_\tau,w_\tau)$ and $(Y_{\tau'},K_{\tau'},w_{\tau'})$ along their common boundary. Thus by Propositions \ref{thm:lagineq} and \ref{prop:branchednonvanishing}, it suffices to show that the instanton homology $I(\widetilde Y,\widetilde K , \widetilde w)$ is nonzero. This can seen via a direct application of Proposition \ref{thm:detection}, but also follows by noting that $(\widetilde Y,\widetilde K)$ is a mapping torus with bundle data $\widetilde w$ and using the excision results of \cite{km-sutures, xie-zhang-sutured}.

\subsubsection{Building the web from the quotient surface}\label{subsec:webbuild}

We next give a more precise account of how to build the web $( Y_\tau,   K_\tau,  w_\tau )$ from the quotient surface, as briefly described earlier in Figures \ref{fig:introweb1} and \ref{fig:introweb2}. 

We first describe an important building block of the construction. Let $C$ be a circle with finite disjoint subsets $\mathcal{R},u\subset C$. Then, with $I=[-1,1]$, set
\begin{align*}
Y_{(C,\mathcal{R},u)} &= C\times I\times I,\\[1mm]
    K_{(C,\mathcal{R},u)} &= C\times \{0\}\times \{0\} \cup \cup_{p\in \mathcal{R}} \{p\} \times [0,1]\times \{0\}\\[1mm]
    w_{(C,\mathcal{R},u)} &= \cup_{p\in u} \{p\} \times [0,1]\times \{0\} 
\end{align*}
Thus $K_{(C,\mathcal{R},u)}$ consists of a core circle $C\times \{0\}\times\{0\}$ together with a collection of prongs, one for each $p\in \mathcal{R}$, and each prong connects $\{p\}\times \{1\}\times \{0\} \in \partial Y_{(C,\mathcal{R},u)}$ to the core $C$; the $1$-manifold $w_{(C,\mathcal{R},u)}$ is an additional set of prongs, one for each point in $u$. 

Let $\tau:(\Sigma, \mathcal{P}, v) \to (\Sigma, \mathcal{P}, v)$ be an orientation-reversing involution of an admissible surface. Then $\overline{\Sigma}:=\Sigma/\tau$ is a connected surface with boundary, possibly non-orientable. Remove an open collar neighborhood of $\partial \overline{\Sigma}$ from $\overline{\Sigma}$, disjoint from $\mathcal{P}\cup v\smallsetminus \text{Fix}(\tau)$, and call the result $\overline{\Sigma}^\circ$, which is diffeomorphic to $\overline{\Sigma}$. Denote by $\Sigma^\circ \subset \Sigma$ the preimage of $\overline{\Sigma}^\circ$ under the quotient map. Then $\Sigma^\circ \to \overline{\Sigma}^\circ$ is a double covering. Let $Y^\circ_\tau$ be the $I$-bundle associated to this double covering:
\[
    I\hookrightarrow Y_\tau^\circ \to \overline{\Sigma}^\circ
\]

Label the components of $\partial \overline{\Sigma}$ as $C_1,\ldots,C_N$. Each $C_i$ is a circle. Write $A_i$ for the $I$-bundle $Y^\circ_{\tau}\to \overline{\Sigma}^\circ$ restricted to $C_i$. Then $A_i$ is a trivial $I$-bundle over $C_i$, an annulus. The boundary of $Y_\tau^\circ$ is the union of $\Sigma^{\circ}$ and the annuli $A_i$, and it is homeomorphic to $\Sigma$. We choose a trivialization of the $I$-bundle $A_i$ to identify $A_i=C_i\times I$. Write $\mathcal{R}_i = \mathcal{P}\cap C_i$ and $u_i = v\cap C_i$. The building block construction applied to each marked circle $(C_i,\mathcal{R}_i,u_i)$ gives a web
\[
    (Y_i, K_i , w_i) := (Y_{(C_i,\mathcal{R}_i,u_i)}, K_{(C_i,\mathcal{R}_i,u_i)}, w_{(C_i,\mathcal{R}_i,u_i)} ).
\]
Lastly, the web $(Y_\tau,K_\tau, w_\tau)$ is defined as follows. The $3$-manifold $Y_\tau$ is the identification space
\[
    Y_\tau = Y_\tau^\circ \cup \cup_{i=1}^{N} Y_i
\]
where each $Y_i$ is glued to $Y_\tau^\circ$ along $A_i$ via the identification of $C_i \times \{-1\} \times I \subset Y_i$ with $A_i=C_i\times I$. Write $K^\circ_\tau$ and $w^\circ_\tau$ for the $I$-bundles obtained from restricting $Y_\tau^\circ$ over the $\tau$-free orbits of $\mathcal{P}$ and $v$, respectively. Thus each of $K^\circ_\tau$ and $w^\circ_\tau$ is a union of intervals. Then $\partial K^\circ_\tau$ is identified with the points of $\mathcal{P}$ not fixed by $\tau$, and $\partial w^\circ_\tau$ with the points of $v$ not fixed by $\tau$. Finally, $K_\tau$ and $w_\tau$ are
\begin{align*}
    K_\tau &= K^\circ_\tau \cup \cup_{i=1}^{N} K_i\\[1mm]
    w_\tau &= w^\circ_\tau \cup \cup_{i=1}^{N} w_i
\end{align*}
This description is related to the definition of $(Y_\tau,K_\tau,w_\tau)$ given at the start of \S \ref{sec:constructionofweb} as follows: each building block $(Y_i,K_i,w_i)$ is the quotient under the double covering $\widetilde Y_\tau \to Y_\tau$ of a tubular neighborhood of a component of the branch locus $\{0\}\times \text{Fix}(\tau)$ in $\widetilde Y_\tau$, and $Y_\tau^\circ$ is the quotient of the complement of the branch locus neighborhoods under the double covering.

\subsubsection{A description of the Lagrangian in the case of genus zero}\label{subsec:genuszero}

We next give a more explicit description of $\Lambda_\tau$ when $\tau:\Sigma_{0,n}\to \Sigma_{0,n}$ is an involution of the sphere with $n$ marked points. This material is used to set up some computations that are done in \S \ref{subsubsec:identificationlag}, and also to establish a connection with moduli spaces of linkages in the $3$-sphere.

\begin{figure}[t]
    \labellist
      \pinlabel{$a'_1$} at 44 203
    \pinlabel{$a'_{r-1}$} at 241 203
    \pinlabel{$a'_{r}$} at 282 202
    \pinlabel{$b_{1}$} at 427 347
    \pinlabel{$b_{s-1}$} at 431 265
    \pinlabel{$b_{s}$} at 427 223
    \pinlabel{$c_{s}$} at 427 140
    \pinlabel{$c_{s-1}$} at 431 99
    \pinlabel{$c_{1}$} at 427 17
    \pinlabel{${\color{greenish}a_{1}}$} at 24 217
    \pinlabel{${\color{greenish}a_{r-1}}$} at 211 217
    \pinlabel{${\color{greenish}a_{r}}$} at 267 217
    \endlabellist
      \centering
  \includegraphics[scale=0.9]{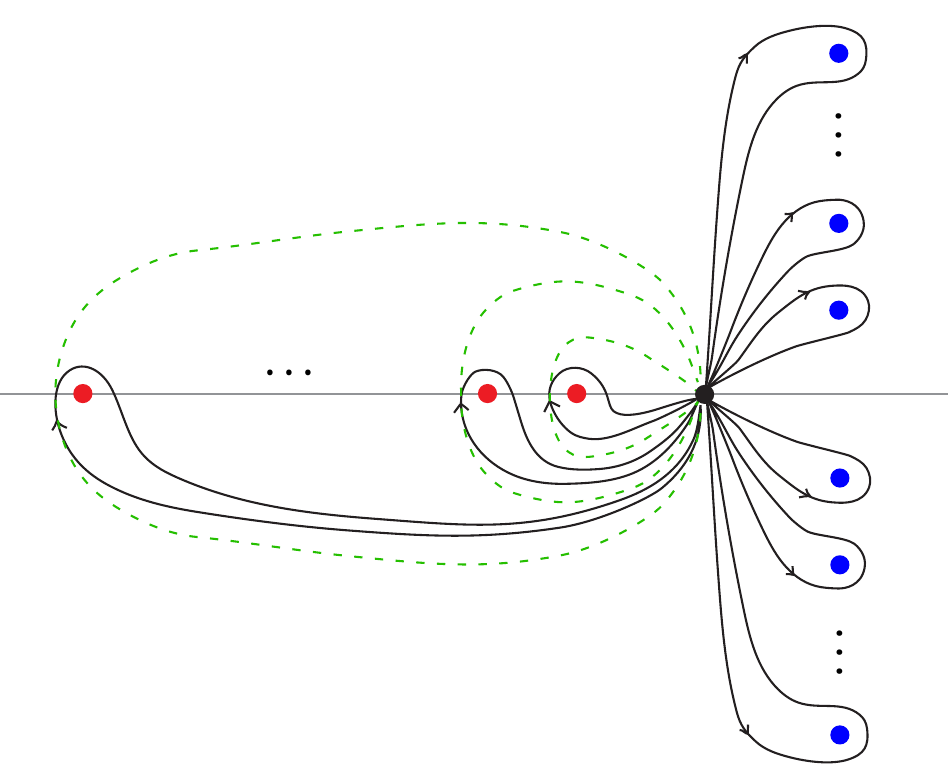}
  \vspace{0.5cm}
  \caption{\small Generators for the fundamental group of $\Sigma\smallsetminus \mathcal{P}$ when $\Sigma$ has genus zero.}
  \label{fig:loopsonp1}
\end{figure}

Assume $n$ is odd. Let $\mathcal{P}=\{p_1,\ldots,p_r,q_1,\overline{q}_1,\ldots,q_s,\overline{q}_s\}$ be a collection $n=r+2s$ distinct points on the Riemann sphere $\Sigma=\mathbb{C}\cup \infty$ where each $p_i$ is real, and each $q_i$ (resp. $\overline{q}_i$) necessarily has non-zero imaginary part. For simplicity we assume that each $p_i<0$ and $\text{Re}(q_i)$ is independent of $i$, so that the points may be arranged as in Figure \ref{fig:loopsonp1}. We have a corresponding presentation
\[
    \pi_1(\Sigma\smallsetminus \mathcal{P}) = \langle a'_1,\ldots ,a'_r, b_1,\ldots, b_s, c_1,\ldots, c_s \; \mid \; a'_1\cdots   a'_r b_1 \cdots b_s = c_1 \cdots  c_s \rangle
\]
where all generators are meridional loops around the punctures. Any orientation-reversing involution $\tau:\Sigma_{0,n}\to \Sigma_{0,n}$ is topologically equivalent to the one induced by complex conjugation here, for some choice of $r,s$. A presentation of $\pi_1(\Sigma\smallsetminus \mathcal{P}) $ which is more convenient for the complex conjugation action is obtained by replacing the $a'_i$ by the generators
\[
    a_i := a'_i a'_{i+1} \cdots  a'_r \;\; (1\leq i \leq r).
\]
In this presentation, the relation is $a_1 b_1\cdots b_s = c_1\cdots c_s$. Complex conjugation is reflection across the real axis in Figure \ref{fig:loopsonp1}. This induces an involution $\tau_\ast$ on $\pi_1(\Sigma\smallsetminus \mathcal{P})$ where 
\[
    \tau_\ast(a_i) = a_i^{-1}, \qquad \tau_\ast(b_j)= c_j.
\]
The moduli space $M_{0,n}$ consists of homomorphisms $\rho:\pi_1(\Sigma\smallsetminus \mathcal{P})\to SU(2)$, up to conjugation, whose values around meridians of the points in $\mathcal{P}$ are traceless. Any such $\rho$ is determined by $A_i=\rho(a_i)$, $B_j=\rho(b_j)$, and $C_j=\rho(c_j)$, and in this way we identify $M_{0,n}$ as
{\footnotesize
\begin{equation} \label{eq:genus0modulidecr}
   \left\{ ( A_1,\ldots, A_r, B_1,\ldots, B_s, C_1,\ldots, C_s) \in SU(2)^{r+2s} \; \mid \;  \begin{array}{c} A_1 B_1 \cdots B_s = C_1 \cdots C_s \\[1mm] 
    \text{tr}(B_j) =\text{tr}(C_j)=\text{tr}(A_{i+1} A_{i}^{-1})=0\end{array} \right\}/\sim
\end{equation}}%
where $1\leq i\leq r$ (with $A_{r+1}=I$), $1\leq j\leq s$ and $\sim $ is conjugation by $SU(2)$. The conditions $\text{tr}(A_{i+1} A_{i}^{-1})=0$ are derived from $a'_{i+1} = a_{i+1} a_{i}^{-1}$. The involution $\tau^\ast$ of $M_{0,n}$ is induced by
\[
   A_i\mapsto A_i^{-1}, \qquad B_j \mapsto C_j.
\]
Therefore, the Lagrangian $\Lambda_\tau = \text{Fix}(\tau^\ast)\subset M_{0,n}$ is identified with the conjugacy classes of tuples $( A_1,\ldots, A_r, B_1,\ldots, B_s, C_1,\ldots, C_s) \in SU(2)^{r+2s}$ in $M_{0,n}$ such that 
{
\begin{equation}\label{eq:genus0modulidecrlambdatau}
  \exists H\in SU(2) : \;\;  A_i = H A_i^{-1} H^{-1}, \;\; B_j = H C_j H^{-1}, \;\;  C_j = H B_j H^{-1}.
\end{equation}}%

\begin{figure}[t]
\small
    \labellist
      \pinlabel{$a'_1$} at 35 -4
      \pinlabel{$a'_{2}$} at 58 -4
     \pinlabel{$a'_{r-2}$} at 99 -4
      \pinlabel{$a'_{r-1}$} at 127 -4
      \pinlabel{$a'_{r}$} at 150 -4
      \pinlabel{$b_{1}$} at 175 -4
      \pinlabel{$b_{2}$} at 200 -4
      \pinlabel{$b_{s-1}$} at 236 -4
      \pinlabel{$b_{s}$} at 261 -4
      \pinlabel{$c_{s}$} at 322 -4
      \pinlabel{$c_{s-1}$} at 347 -4
      \pinlabel{$c_{2}$} at 385 -4
      \pinlabel{$c_{1}$} at 412 -4
      \pinlabel{$h$} at 161 51
    \endlabellist
      \centering
  \includegraphics[scale=0.95]{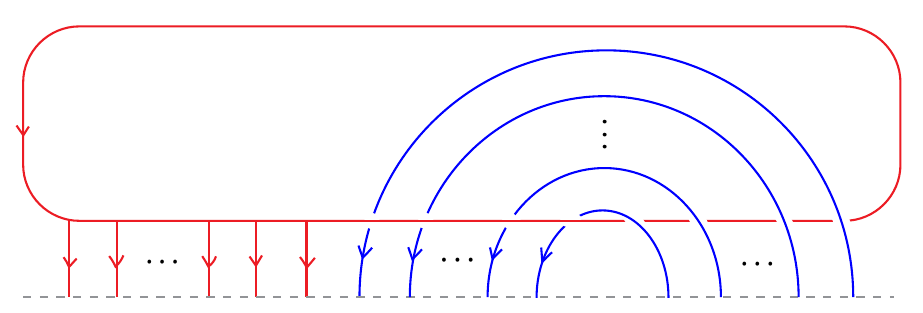}
  \vspace{0.5cm}
  \caption{\small The meridional loops around each arc, oriented via the right-hand rule, determine a Wirtinger presentation for the fundamental group of the web complement $Y_\tau\smallsetminus K_\tau$.}
  \label{fig:webpi1}
\end{figure}

Next, a Wirtinger presentation for the web group $\pi_1(Y_\tau\smallsetminus K_\tau)$ is obtained from Figure \ref{fig:webpi1}, in which an arc-label is the name of the meridional loop around the corresponding arc, oriented via the right-hand rule. Writing $a_i = a'_i\cdots a'_r$ as before, we obtain the presentation
\[
    \pi_1(Y_\tau\smallsetminus K_\tau ) = \langle a_1,\ldots, a_r, b_1,\ldots, b_s, c_1,\ldots, c_s, h   \;\mid\;   a_1 b_1 \cdots b_s = c_1 \cdots  c_s ,\;\, h c_j  =  b_j h \rangle
\]
We make the following observation. In Figure \ref{fig:loopsonp1}, rotate the vertical line containing the points $q_j$ and their conjugates so that $\mathcal{P}\subset \R$, with loops ordered as $a'_1,\ldots,a'_r,b_1,\ldots,b_s,c_s,\ldots,c_1$ from left to right; the basepoint defining the fundamental group is dragged below the real line in the process. Upon tilting the resulting picture to lie horizontal, we obtain an identification between the punctured plane $\C\smallsetminus \mathcal{P}$ and the boundary of the picture in Figure \ref{fig:webpi1}. Under this identification, the loop $a'_i$ (resp. $b_j,c_j$) in Figure \ref{fig:loopsonp1} is identified with the same-named loop in Figure \ref{fig:webpi1}. It follows that the map $ \pi_1(\Sigma\smallsetminus \mathcal{P} )\to \pi_1(Y_\tau\smallsetminus K_\tau )$ is the obvious inclusion homomorphism.

The traceless character variety $\mathfrak{X}(Y_\tau,K_\tau)$ is then identified as
{\footnotesize
\begin{equation} \label{eq:genus0modulidecrweb}
 \left\{ ( A_1,\ldots, A_r, B_1,\ldots, B_s, C_1,\ldots, C_s, H) \in SU(2)^{r+2s+1} \; \mid \;  \begin{array}{c} A_1 B_1 \cdots B_s = C_1 \cdots C_s \\[1mm] 
    \text{tr}(B_j) =\text{tr}(C_j)=\text{tr}(A_{i+1} A_{i}^{-1})=0\\[1mm]
    H C_j = B_j H, \; \text{tr}(H ) =0, \; \text{tr}(A_i H ) =0   
    \end{array} \right\}/\sim
\end{equation}}
The conditions $\text{tr}(H)=0$ and $\text{tr}(A_iH)=0$ follow from $h$ and $a_i h$ being meridional loops.

It follows from Theorem \ref{thm:webintro} that elements of \eqref{eq:genus0modulidecrweb} map onto the set of elements in \eqref{eq:genus0modulidecr} satisfying \eqref{eq:genus0modulidecrlambdatau}, by the forgetful map which discards $H$, and that this is a two-to-one map. Of course, with the explicit descriptions given, it is straightforward to verify this.

\subsubsection{ Relation to the moduli space of linkages}\label{subsec:linkages}

Consider the $N$-sphere $S^N$ with its standard round metric, normalized so that great circles have length $2\pi$. Fix $n\geq 0$, and a tuple $(d_1,\ldots,d_n)\in [0,\pi]^n$. A {\emph{closed $n$-linkage}} in $S^N$ of type $(d_1,\ldots,d_n)$ is a sequence of points $(A_1,\ldots,A_n)$ in $S^N$ satisfying
\[
    \text{dist}(A_i,A_{i+1}) = d_i, \qquad 1\leq i \leq n
\]
where we interpret $A_{n+1}=A_1$. If all the $d_i$ are equal to a single constant $d$, then we say $(A_1,\ldots,A_n)$ is a closed $n$-linkage of type $d$. Consider the moduli space
\[
    \mathscr{M}_{n}(S^N) = \left\{\text{closed } n\text{-linkages in } S^N \text{ of type } \pi/2 \right\}/\sim
\]
where the equivalence $\sim$ is induced by the natural action of orientation-preserving isometries of $S^N$ on linkages. Moduli spaces of this sort have been studied extensively, see \cite{treloar,kapovich1999moduli,kirk-klassen}.

Now consider an orientation-reversing involution $\tau:\Sigma_{0,n}\to \Sigma_{0,n}$ where $\Sigma$ is a sphere, with all $n$ marked points fixed by $\tau$. Identifying $S^3$ with $SU(2)$, for $A,A'\in SU(2)$ we have
\[
    \text{dist}(A,A') = \text{arccos}\left(\frac{1}{2}\text{tr}(A^{-1} A') \right),
\]
and by sending a linkage $(A_1,\ldots,A_n)$ normalized so that $A_1=1$ to the corresponding tuple in  \eqref{eq:genus0modulidecr}, we obtain an induced identification of moduli spaces
\begin{equation}\label{eq:identwithlinkages}
  \mathscr{M}_{n}(S^3) \cong M_{0,n} 
\end{equation}
Like $M_{0,n}$, the moduli space of linkages $\mathscr{M}_n(S^3)$ can be equipped with its own natural symplectic structure, and with the appropriate conventions the identification above is one of symplectic manifolds, as established by Treloar in \cite[Theorem 7.6]{treloar}; see also \cite{kapovich1999moduli}.

\begin{figure}[t]
      \centering
  \includegraphics[scale=0.5]{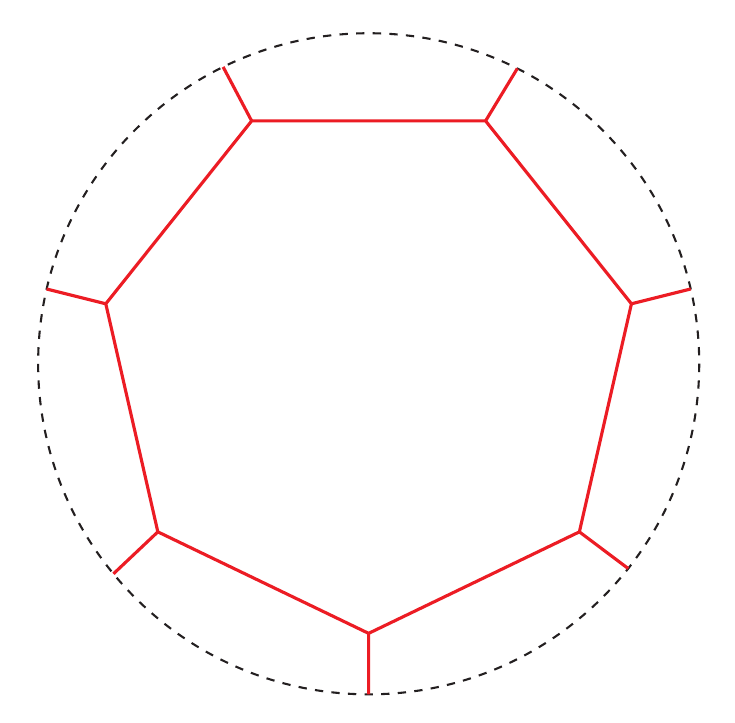}
  \caption{\small The depicted planar web is $(Y_\tau,K_\tau)$ where $\tau$ is reflection of $S^2$ across the equator, with $n$ marked points all on the equator; the illustration has $n=7$. The traceless $SU(2)$ character variety $\mathfrak{X}(Y_\tau,K_\tau)$ is identified with the moduli space of closed $n$-linkages in the $2$-sphere, where the linkage lengths are all $\pi/2$.}
  \label{fig:linkagesweb}
\end{figure}

Let $\iota:SU(2)\to SU(2)$ be the map which sends $A$ to $A^{-1}$. This is an orientation-reversing isometric involution on the $3$-sphere and it induces an involution
\[
    \iota_\ast: \mathscr{M}_n(S^3) \to \mathscr{M}_n(S^3),
\]
and the fixed point set of $\iota_\ast$ coincides with the fixed point set of $\tau^\ast$ under the identification \eqref{eq:identwithlinkages}. Identifying $SU(2)$ with the unit quaternions and referring to \eqref{eq:genus0modulidecrlambdatau}, by conjugating $H$ so that it is $\mathbf{k}$, the conditions $A_i=\mathbf{k} A_i^{-1} \mathbf{k}^{-1}$ yield that each $A_i$ is in the $2$-sphere
\[
     S^2_{1\mathbf{i}\mathbf{j}} := \{ x + y\mathbf{i} + z \mathbf{j} \; : \; x^2+y^2+z^2=1\} \subset SU(2)
\]
In particular, we have the following. There is a natural map
\[
    \mathscr{M}_{n}(S^2)  \to \mathscr{M}_{n}(S^3) 
\]
from linkages in $S^2$ to those in $S^3$ induced by embedding the $2$-sphere into $S^3$ via $S^2_{1\mathbf{i}\mathbf{j}}\subset SU(2)$. There is a map from $\mathfrak{X}(Y_\tau,K_\tau)$, as given in \eqref{eq:genus0modulidecrweb} with $s=0$, to $\mathscr{M}_n(S^2)$, sending $(A_1,\ldots,A_n,H)$, after conjugating it so that $H=\mathbf{k}$, to the linkage in $S^2=S^2_{1\mathbf{i}\mathbf{j}}$ determined by $(A_1,\ldots,A_n)$. See Figure \ref{fig:linkagesweb} for an example of this particular type of web. This map from $\mathfrak{X}(Y_\tau,K_\tau)$ to $\mathscr{M}_n(S^2)$ is a diffeomorphism, and with the above identifications we have a commutative diagram
\begin{equation*}
\begin{tikzcd}
\mathscr{M}_{n}(S^2) \arrow[d, "\cong"']  \arrow[r]& \mathscr{M}_{n}(S^3) \arrow[d, "\cong"] \\
\mathfrak{X}(Y_\tau,K_\tau) \arrow[r, "\mathfrak{r}"] & M_{0,n}
\end{tikzcd}
\end{equation*}
That the map $\mathfrak{r}$ is a double cover onto its image can be seen from the top arrow, in terms of linkages: the moduli space $\mathscr{M}_{n}(S^2) $ has a free involution induced by an orientation-reversing isometric involution $\tau$ given by reflection; once linkages in $S^2$ are viewed inside $S^3$, linkages related by $\tau$ are identified, as $\tau$ extends to an orientation-preserving isometry of $S^3$.

\subsection{Lagrangians from standard pairs}\label{sec:lagstd}

We next study how the Lagrangians $\Lambda_\tau$ associated to orientation-reversing involutions of $\Sigma$ interact with the Lagrangians constructed in \cite{ds-punctured}, which come from a simple class of webs defined inside handlebody $3$-manifolds. We consider the cases of the moduli spaces $M_{g,n}$ and $M_{g}^\text{odd}$ separately, to keep inline with the conventions of \cite{ds-punctured}.

\subsubsection{Lagrangians in $M_{g,n}$}\label{subsec:standardpairs1}

Suppose $(Y,K)$ is a web with boundary. Choose an arc on $\partial Y \smallsetminus K$ and push the interior of the arc slightly into the interior of $Y$ to obtain a properly embedded arc $a\subset Y$ disjoint from $K$. We say that $(Y,K\cup a)$ is obtained from $(Y,K)$ by attaching a trivial arc. 

For each $g,n\in \Z_{\geq 0}$, fix once and for all a marked surface $\Sigma_{g,n}=(\Sigma,\mathcal{P})$ where $\Sigma$ has genus $g$ and $|\mathcal{P}|=n$. Next suppose $g\geq 0$ and $n\geq 3$, with $n=2m+3$ odd. Take an unknotted $\mathsf{Y}$-shaped graph in $B^3$. Add $g$ many $1$-handles to $B^3$, with regions disjoint from the trivalent graph, and then attach $m$ trivial arcs. The result $(Y,K)$ is a web where $Y$ is a solid handlebody of genus $g$ and $\partial Y \cap K$ has $n$ points. In particular, we may choose an identification of the boundary of $(Y,K)$ with $\Sigma_{g,n}$. We call $(Y,K)$ a {\emph{standard $(g,n)$ pair of type I}}.

For a slight variation, suppose $g\geq 1$ and $n\geq 1$, with $n=2m+1$ odd. Start with a solid torus $S^1\times D^2$ with the web which is the union of a core circle $S^1\times \{0\}$ together with $\{1\}\times [0,1]$, an arc connecting the core to the boundary. Then attach $g-1$ many $1$-handles to the solid torus, attached away from the web, and then attach $m$ trivial arcs. The result $(Y,K)$ again is such that $Y$ is a solid handlebody of genus $g$ and $\partial Y \cap K$ has $n$ points, and we may identify the boundary of $(Y,K)$ with $\Sigma_{g,n}$. We call $(Y,K)$ a {\emph{standard $(g,n)$ pair of type II}}.

Recall that the curve complex $\mathcal{C}(\Sigma_{g,n})$ is a simplicial complex whose vertex set $\mathcal{C}(\Sigma_{g,n})^{(0)}$ consists of isotopy classes of essential and non-peripheral simple closed curves in the punctured surface $\Sigma\smallsetminus \mathcal{P}$. Suppose $(Y,K)$ is a web with boundary $\Sigma_{g,n}$. Define the disk sets
\begin{align*}
    \mathscr{D} &= \mathscr{D}(Y,K) = \left\{ [\gamma] \; \mid \; \gamma=\partial D, \; D \text{ a disk in } Y, \; D\cap K= \emptyset \right\} \subset \mathcal{C}(\Sigma_{g,n})^{(0)} \\[2mm]
    \mathscr{A}  &= \mathscr{A}(Y,K) = \left\{ [\gamma] \; \mid \; \gamma=\partial D, \; D \text{ a disk in } Y, \; D\pitchfork K = \text{ point} \right\} \subset \mathcal{C}(\Sigma_{g,n})^{(0)} 
 \end{align*}
Here, the disks are properly embedded in $Y$, and the condition $D\pitchfork K $ should be interpreted as saying that $D$ is transverse to the edges and vertices of $K$, and so in particular is disjoint from the vertices. Next, suppose $w\subset Y$ is a $1$-manifold with $\partial w = w\cap K$ and $w\cap \partial Y =\emptyset$. For $\varepsilon\in \{0,1\}$ define
\begin{align*}
    \mathscr{D}^\varepsilon &= \mathscr{D}^\varepsilon(Y,K,w) = \left\{ [\gamma]  \mid  \gamma=\partial D,  D \text{ a disk in } Y,  D\cap K= \emptyset,  [D]\cdot [w]\equiv \varepsilon \!\!\! \pmod{2} \right\} 
\end{align*}
If $(Y,K,w)$ is such that $(Y,K)$ is a standard pair, call $(Y,K,w)$ a {\emph{standard triple}}. It follows from Proposition \ref{prop:pi1surjcondition} that for such a standard triple, $\mathfrak{X}(Y,K,w)$ is a smoothly embedded Lagrangian in $M_{g,n}$. As explained in \cite{ds-punctured}, the diffeomorphism type of $\mathfrak{X}(Y,K,w)$ is given by
\begin{align*}\label{eq:lagrangianidentification}
	\left( S^3 \right)^{g} \times \left(S^2 \right)^{(n-3)/2} \quad & \textup{(type I)} \\[2mm]
		S^1 \times \left( S^3 \right)^{g-1} \times \left(S^2 \right)^{(n-1)/2} \quad  & \textup{(type II)}  
\end{align*}

The definition of standard pair given here is related to the one given in \cite{ds-punctured} by removing a small $3$-ball neighborhood of the trivalent vertex, introducing a new boundary component which is a $3$-pointed sphere. However, as the character variety of a $3$-pointed sphere is a single flat connection and there is a unique flat connection extending over the $3$-ball with the trivalent vertex, the resulting Lagrangians in $M_{g,n}$ are the same for both definitions.

For the following statement, note that given an orientation-reversing involution $\tau$ of $\Sigma_{g,n}$ there is a naturally induced involution $\boldsymbol{\tau}$ on the curve complex $\mathcal{C}(\Sigma_{g,n})$.

\begin{prop}\label{prop:diskcriterion}
    Suppose $g\geq 0$ and $n$ is odd. Let $\tau$ be an orientation-reversing involution of $\Sigma_{g,n}$, and $(Y,K,w)$ a standard triple with boundary $\Sigma_{g,n}$. Then the Lagrangians $\mathfrak{X}(Y,K,w)$ and $\Lambda_\tau$ in $M_{g,n}$ are displaceable by Hamiltonian isotopy if and only if at least one of
    \begin{gather*}
    \mathscr{D}(Y,K) \cap \boldsymbol{\tau}(\mathscr{A}(Y,K) ), \\[2mm]
\mathscr{D}^\varepsilon(Y,K,w)\cap \boldsymbol{\tau}(\mathscr{D}^{1-\varepsilon}(Y,K,w \cup \textup{Fix}(\tau))), \qquad \varepsilon \in \{0,1\}
    \end{gather*}
    is nonempty. Here $\textup{Fix}(\tau)$ is a copy of the fixed set of $\tau$ pushed slightly into the interior of $Y$.
\end{prop}

\begin{proof}
    By Theorems \ref{thm:lagineq} and \ref{thm:weblag}, the Lagrangians $\mathfrak{X}(Y,K,w)$ and $\Lambda_\tau$ are displaceable by Hamiltonian isotopy if and only if the following instanton homology vanishes:
    \begin{equation}\label{eq:webgluedfirstpass}
      I\left(   (Y_\tau, K_\tau, w_\tau) \cup_{\Sigma_{g,n}} (Y,K,w) \right) =0.
    \end{equation}
     Note $w_\tau=\emptyset$. By gluing two copies of $(Y,K)$ together along $\Sigma_{g,n}$ using $\tau$, we obtain a web $(\widetilde Y, \widetilde K )$ with an involution which interchanges the two copies of $(Y,K)$ and acts as $\tau$ on $\Sigma_{g,n}$:
     \[
        (\widetilde Y, \widetilde K ) = (Y,K) \cup_{\tau}   (Y,K).
     \]
     Let $\widetilde w$ be the union of the two copies of $w$ together with $\textup{Fix}(\tau)$ in $\Sigma_{g,n}$. Then $(\widetilde Y,\widetilde K, \widetilde w)$ is a double branched cover over the web in \eqref{eq:webgluedfirstpass} in the sense of \S \ref{subsec:doublebranched}. Then the vanishing \eqref{eq:webgluedfirstpass} is equivalent to 
     \[
        I(\widetilde Y,\widetilde K, \widetilde w)=0
     \]
     by Proposition \ref{prop:branchednonvanishing}. The result then follows from the disk set detection result for standard pairs given in \cite[Proposition 7.3]{ds-punctured}, after pushing $\textup{Fix}(\tau)$ into one of the two $(Y,K,w)$.
\end{proof}

\subsubsection{Lagrangians in the odd character variety}\label{subsec:stdodd}

We now turn to Lagrangians in the odd character variety. We slightly modify the description of a type II standard pair above. Let $g,n\geq 1$, with $n=2m+1$ odd. Again start with $S^1\times D^2$, and consider as before the core circle the part of the web with traceless meridional condition, but now instead view the arc as having $-\text{id}$ meridional condition. Attach $g-1$ many $1$-handles to the solid torus, and attach $m$ trivial arcs, but now view these trivial arcs as having $-\text{id}$ meridional condition. The result $(Y,K,w)$ has $Y$ a genus $g$ handlebody, with $K$ the single core circle and $w$ the union of the arc connecting $K$ to $\partial Y$ and the trivial arcs. We allow $w$ to be modified further by adding closed circles in the interior of $Y\smallsetminus K\cup w$. Upon choosing an identification of the boundary with $(\Sigma,v)$ where $|v|$ is odd, we call any such $(Y,K,w)$ a {\emph{standard triple}} in this setting.

In this case, we identify $M_{g}^{\text{odd}}$ with the moduli space $M(\Sigma,v)$ where $v$ is any set of $n$ points on $\Sigma$. Proposition \ref{prop:pi1surjcondition} implies that $\mathfrak{X}(Y,K,w)$ is a smoothly embedded Lagrangian in $M_{g}^{\text{odd}}$, and
\[
    \mathfrak{X}(Y,K,w) \cong (S^3)^{g-1}.
\]
Just as in the previous subsection, the definition of standard triple given here is slightly different from what is used in \cite{ds-mcg,ds-punctured}. To obtain the version in those references, delete a tubular neighborhood $\nu(K)$ of the circle $K$. This removes $K$ and introduces a torus boundary component intersecting $w$ in an odd number of points. As the character variety of this odd-marked torus consists of a single flat connection, and it extends uniquely over the solid torus neighborhood of $K$, the resulting Lagrangians in $M(\Sigma,v)$ are the same for both definitions.

To formulate an analogue of Proposition \ref{prop:diskcriterion}, we introduce some definitions from \cite{ds-punctured}. Fix a web $(Y,K,w)$ with boundary $(\Sigma,v)$. Let $\nu(K)\subset Y$ be a solid torus neighborhood of $K$. Set
\begin{align*}
	\underline{\mathscr{N}}(Y,K) &= \{ [\gamma] \; \mid \; \gamma = \partial D, \; D\small \text{ a disk in } Y\smallsetminus K, \; \gamma \text{ non-separating }   \}  \subset \mathcal{C}(\Sigma)^{(0)} \\[3mm]
	\underline{\mathscr{A}}(Y,K) &= \left\{ [\gamma] \, \mid \,    \gamma \subset \partial A, \; A \small \text{ an annulus in } Y\smallsetminus \nu(K), \; \partial A\smallsetminus \gamma \text{ essential on } \partial \nu(K)  \right\}  \subset \mathcal{C}(\Sigma)^{(0)}
\end{align*}
Next, we introduce the {\emph{sign-twisted curve complex}}. This is the simplicial complex $\mathcal{C}^\text{tw}(\Sigma,v)$ whose vertices are equivalence classes of pairs $(\gamma,\epsilon)$, where $\gamma$ is a simple closed curve in $\Sigma\smallsetminus v$ which is essential in $\Sigma$ and $\epsilon\in \{-1,1\}$; pairs $(\gamma,\epsilon), (\gamma',\epsilon')$ are equivalent if $\gamma$ is isotopic to $\gamma'$ by an isotopy that passes transversely through $v$ in $m$ points, where $(-1)^m = \epsilon\epsilon'$. A collection of vertices spans a simplex if the underlying curves can be isotoped to be disjoint. Write $\mathcal{N}(\Sigma,v)$ for the subcomplex of ${\mathcal{C}}^\text{tw}(\Sigma,v) $ whose simplices are spanned by the non-separating curves in $\Sigma$. Then define
\begin{align*}
	\mathscr{D}(Y,K,w) &= \{ [\gamma, \epsilon] \; \mid \gamma = \partial D, \;  D \small\text{ a disk in } Y, \; D\cap K=\emptyset, \; D\cdot w \equiv \tfrac{1}{2}(1-\epsilon) \, (\text{mod } 2) \} \\[2mm]
    \mathscr{N}(Y,K,w) &= \mathscr{D}(Y,K,w) \cap \mathcal{N}(\Sigma,v)^{(0)}
\end{align*}
Note $\mathscr{D}(Y,K,w) \subset  \mathcal{C}^{\text{tw}}(\Sigma,v)^{(0)} $. Given an orientation-reversing involution $\tau$ of $(\Sigma,v)$, there is a simplicial involution on the sign-twisted curve complex defined as follows:
\begin{align*}
    \sigma_{\tau}: \mathcal{C}^\text{tw}(\Sigma,v)\to \mathcal{C}^\text{tw}(\Sigma,v),\\[2mm]
    \sigma_\tau\left([\gamma,\epsilon]\right) = [\tau(\gamma), (-1)^{1+\gamma\cdot \text{Fix}(\tau)}\epsilon]
\end{align*}
The analogue of Proposition \ref{prop:diskcriterion} in this setting is the following.

\begin{prop}\label{prop:stdpairdispoddchar}
    Suppose $\tau$ is an orientation-reversing involution of an admissible pair $(\Sigma,v)$, and $(Y,K,w)$ a standard triple with boundary $(\Sigma,v)$. Then the Lagrangians $\mathfrak{X}(Y,K,w)$ and $\Lambda_\tau$ in $M(\Sigma,v)$ are Hamiltonian displaceable if and only if at least one of the following is nonempty:
    \begin{align*}
        \underline{\mathscr{N}}(Y,K) \cap \boldsymbol{\tau} (\underline{\mathscr{A}}(Y,K) ),\\[2mm]
        \mathscr{D}(Y,K,w) \cap \sigma_\tau(\mathscr{D}(Y,K,w)).
    \end{align*}
\end{prop}

\begin{proof}
The proof is the same as that of Proposition \ref{prop:diskcriterion}, except the last step appeals to the disk set detection result for standard pairs in the odd character variety given in \cite[Corollary 10.2]{ds-punctured}.
\end{proof}

\section{Non-orientable Lagrangians in $\text{Bl}_5\mathbb{C} \mathbb{P}^2$}\label{sec:nonorientableinb5p2}

Let $\text{Bl}_5\mathbb{C} \mathbb{P}^2$ be the complex projective plane blown-up at five generic points (no three points are co-linear). Any choice of K\"{a}hler form $\omega$ with $[\omega]=c_1(\text{Bl}_5\mathbb{C} \mathbb{P}^2)$ gives $\text{Bl}_5\mathbb{C} \mathbb{P}^2$ the structure of a monotone symplectic manifold. Moreover, by a result of McDuff \cite{mcduff}, all symplectic forms $\omega$ on $\text{Bl}_5\mathbb{C} \mathbb{P}^2$ with $[\omega]=c_1(\text{Bl}_5\mathbb{C} \mathbb{P}^2)$ are symplectomorphic to one another. We refer to $\text{Bl}_5\mathbb{C} \mathbb{P}^2$ with any of these equivalent monotone symplectic forms as a {\emph{symplectic del Pezzo surface}}.

The moduli space $M_{0,5}$ associated to the sphere with $5$ marked points is symplectomorphic to the symplectic del Pezzo surface $\text{Bl}_5\mathbb{C} \mathbb{P}^2$. As explained in \cite{ds-punctured}, this follows from the diffeomorphism $M_{0,5}\cong \text{Bl}_5\mathbb{C} \mathbb{P}^2$ established in \cite{kirk}, the fact that the symplectic structure on $M_{0,5}$ is monotone, and the uniqueness of the monotone symplectic structure on $\text{Bl}_5\mathbb{C} \mathbb{P}^2$.

In this section we study Lagrangians in $M_{0,5}$ using the techniques of the previous sections (and also the work \cite{ds-punctured}) and then deduce results about Lagrangians in $\text{Bl}_5\mathbb{C} \mathbb{P}^2$.

\subsection{Displacement results}

Let us recall from \cite{ds-punctured} that to every isotopy class $\gamma$ of essential, non-peripheral simple closed curve in $\Sigma\smallsetminus \mathcal{P}$ and choice of sign $\epsilon\in \{+,-\}$ there is an associated Lagrangian sphere $\Lambda_\gamma^\epsilon\subset M_{0,5}$, and every Lagrangian sphere in $M_{0,5}$ is Hamiltonian isotopic to some $\Lambda_\gamma^\epsilon$. 

The Lagrangian $\Lambda_\gamma^\epsilon$ is defined as follows. Attach a $2$-handle to $\Sigma\times [0,1]$ along $\gamma\times \{1\}$. The result has three boundary components: $\Sigma\times \{0\}$ and two new sphere components. To the new boundary component that intersects $\mathcal{P}\times [0,1]$ in two points, glue in a $3$-ball with an unknotted arc connecting the two points. To the boundary component that intersects $\mathcal{P}\times [0,1]$ in three points, glue in a $3$-ball with a standard $\mathsf{Y}$-shaped graph whose endpoints are the three points. We call the resulting web $(Y_\gamma,K_\gamma)$; it is a standard pair of type I with boundary $\Sigma_{0,5}$. Let $w_\gamma^\epsilon$ be empty if $\epsilon=+$ and an arc connecting the two components of $K_\gamma$ if $\epsilon=-$. Then
\[
    \Lambda_\gamma^\epsilon := \mathfrak{X}(Y_\gamma,K_\gamma,w_\gamma^\epsilon) \subset M_{0,5}.
\]

\begin{proof}[Proof of Theorem \ref{thm:introcp2blowupfirstresult}]

We begin by showing the equivalence of \ref{list:item1tfae5ptblowupintro} and \ref{list:item2tfae5ptblowupintro}. This is an application of Proposition \ref{prop:diskcriterion}, and so we first consider the relevant disk sets that were defined in \S \ref{subsec:standardpairs1}. By \cite[Lemma 8.2]{ds-punctured}, for the standard pair $(Y_\gamma,K_\gamma)$ we have that
    \[
        \mathscr{D}(Y_\gamma,K_\gamma) = \{[\gamma]\}\subset \mathcal{C}(\Sigma_{0,5})^{(0)} 
    \]
    and also that the isotopy classes of curves in $\mathscr{A}(Y_\gamma,K_\gamma)$ are distinct from $\gamma$ and can be displaced from $\gamma$. In fact, more is true. Suppose $\gamma'$ is an essential non-peripheral simple closed curve in $\Sigma\smallsetminus \mathcal{P}$, not isotopic to and disjoint from $\gamma$. As $\gamma$ separates $\Sigma_{0,5}$ into a disk with $2$ marked points and a disk with $3$ marked points, by our assumptions $\gamma'$ lies on the side of the thrice-punctured disk, and together with $\gamma$ it bounds an annulus $A$ such that $A\cap \mathcal{P}$ is one point. Take the union of $A$ with a disk $D\subset Y_\gamma\smallsetminus K_\gamma$ that $\gamma$ bounds, and push its interior slightly into $Y$ to obtain a disk with boundary $\gamma'$ that intersects $K_\gamma$ transversely in a single point. Thus $[\gamma']\in \mathscr{A}(Y_\gamma,K_\gamma)$. In summary,
    \[
        \mathscr{A}(Y_\gamma,K_\gamma) = \{[\gamma'] \; \mid \; [\gamma']\neq [\gamma], \; \gamma\cap \gamma' = \emptyset\} \subset  \mathcal{C}(\Sigma_{0,5})^{(0)}. 
    \]
    Furthermore, for any $\varepsilon\in \{0,1\}$ the computation of $\mathscr{D}(Y_\gamma,K_\gamma)$ above easily implies
    \[
        \mathscr{D}^{\varepsilon}(Y_\gamma,K_\gamma,w^\epsilon_\gamma) = \begin{cases} \{[\gamma] \}, &   (-1)^\varepsilon = \epsilon \\[2mm]
        \emptyset , &  \text{otherwise}\end{cases}
    \]
    In particular, since $\text{Fix}(\tau)$ is mod two nullhomologous in $\Sigma$, for any $\epsilon\in \{0,1\}$ we obtain
    \[
        \mathscr{D}^\varepsilon(Y_\gamma,K_\gamma,w_\gamma^\epsilon)\cap \boldsymbol{\tau}(\mathscr{D}^{1-\varepsilon}(Y_\gamma,K_\gamma,w_\gamma^\epsilon \cup \textup{Fix}(\tau))) = \emptyset.
    \]
    Proposition \ref{prop:diskcriterion} then says that $\Lambda_\tau$ and $\Lambda_\gamma^\epsilon$ are displaceable by Hamiltonian isotopy if and only if 
    \begin{equation}\label{eq:proofofm05nonemptyint}
        \mathscr{D}(Y_\gamma,K_\gamma) \cap \boldsymbol{\tau}(\mathscr{A}(Y_\gamma,K_\gamma) ) \neq  \emptyset.
    \end{equation}
    By the descriptions of $\mathscr{D}(Y_\gamma,K_\gamma)$ and $\mathscr{A}(Y_\gamma,K_\gamma)$ above, this is true if and only if $\gamma$ and $\tau(\gamma)$ are not isotopic and displaceable by isotopy in $\Sigma_{0,5}$. Thus \ref{list:item1tfae5ptblowupintro} and \ref{list:item2tfae5ptblowupintro} are equivalent.

    It remains to show that \ref{list:item2tfae5ptblowupintro} and \ref{list:item3tfae5ptblowupintro} are equivalent. By \cite[\S 4]{kerckhoff}, we may equip $\Sigma\smallsetminus \mathcal{P}$ with a hyperbolic metric for which $\tau$ is an isometry, and we may then isotope $\gamma$ so that it is an embedded geodesic, see \cite[Proposition 1.6]{farb-margalit}. Then, given that distinct geodesics have minimal intersection \cite[Corollary 1.9]{farb-margalit}, condition \ref{list:item2tfae5ptblowupintro} is true if and only if $\gamma\cap \tau(\gamma) = \emptyset$. Note that $\tau$ extends to an involution of the sphere $\Sigma_{0,5}$ which, given that it has nonempty fixed point set, must have $\text{Fix}(\tau)$ a circle dividing $\Sigma$ into two disks, with $\tau$ interchanging the disks. In particular, $\gamma\cap \tau(\gamma)=\emptyset$ if and only if $\gamma\cap \text{Fix}(\tau)=\emptyset$. This completes the proof.
\end{proof}

\begin{figure}[t]
\small
    \labellist
      \pinlabel{$(\gamma_1,+)$} at 0 250
       \pinlabel{$(\gamma_1,-)$} at -19 210
       \pinlabel{$(\gamma_2,+)$} at 10 50
       \pinlabel{$(\gamma_2,-)$} at -10 80
      \pinlabel{$\text{Fix}(\tau)$} at -25 146
    \endlabellist
      \centering
  \includegraphics[scale=0.5]{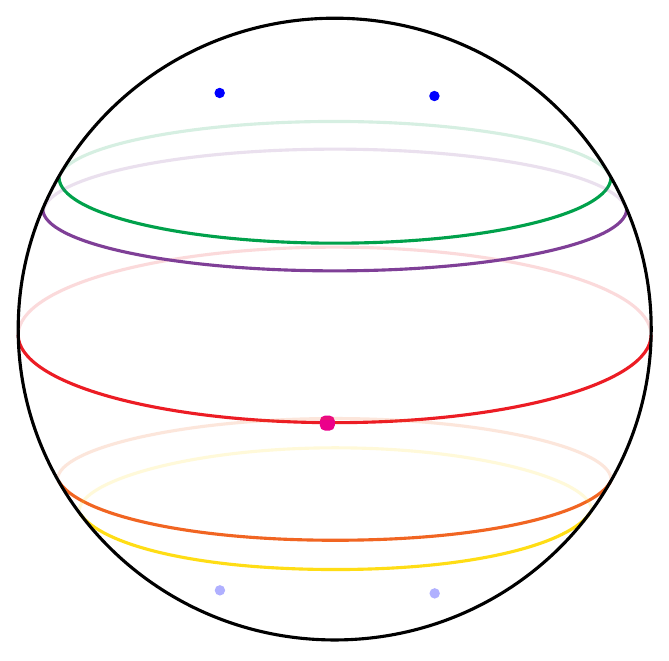}
  \caption{\small Depicting $\tau$ as reflection of the $2$-sphere across the equator, with exactly one of the five marked points fixed by $\tau$, there are exactly four isotopy classes of signed curves that are disjoint from $\text{Fix}(\tau)$. }
  \label{fig:fourlagspheres}
\end{figure}

\begin{proof}[Proof of Corollary \ref{cor:inv05case}]

Let $\tau:\Sigma_{0,5}\to \Sigma_{0,5}$ be an orientation-reversing involution and write 
\[
    5-2i=|\mathcal{P}\cap \text{Fix}(\tau)|, \qquad i\in \{0,1,2\}.
\]
Then $\Sigma\smallsetminus \text{Fix}(\tau)$ is two open disks, each with $i$ points from $\mathcal{P}$. By Theorem \ref{thm:introcp2blowupfirstresult}, $\Lambda_\tau$ and $\Lambda_\gamma^\epsilon$ are displaceable if and only if $\gamma$ is isotopic into one of the two disks. If $i=0$ then any such $\gamma$ is nullhomotopic, and if $i=1$, then $\gamma$ is peripheral, both contradictions to the general assumptions on $\gamma$. Thus we must have $i=2$, or equivalently $|\mathcal{P}\cap \text{Fix}(\tau)|=1$. There is a single essential simple closed curve in a twice punctured disk which is not peripheral to either of the two punctures. It follows that $\gamma$ can be one of two isotopy classes of curves, depending on which disk of $\Sigma\smallsetminus \text{Fix}(\tau)$ it is in. The additional choice of a sign $\epsilon$ gives four possible Lagrangians $\Lambda_\gamma^\epsilon$ that are displaceable from $\Lambda_\tau$ by Hamiltonian isotopy. See Figure \ref{fig:fourlagspheres}.
\end{proof}

\begin{proof}[Proof of Theorem \ref{thm:many2rps}]
Let $\tau$ and $\tau'$ be orientation-reversing involutions of $\Sigma_{0,5}$ which each fix exactly one point of $\mathcal{P}$. In \S \ref{subsubsec:identificationlag}, we will see that the associated Lagrangians $\Lambda_\tau$ and $\Lambda_{\tau'}$ are each diffeomorphic to $2\mathbb{R}\mathbb{P}^2$. We must show that if $\text{Fix}(\tau)$ and $\text{Fix}(\tau')$ are not isotopic in $\Sigma_{0,5}$, then $\Lambda_\tau$ and $\Lambda_{\tau'}$ are not Hamiltonian isotopic in $M_{0,5}$. 

Let $\gamma_1$ and $\gamma_2$ be the two isotopy classes of essential non-peripheral simple closed curves which are disjoint from $\text{Fix}(\tau)$ provided by Corollary \ref{cor:inv05case}. Then $\Lambda_\tau$ is displaceable from, and in fact disjoint from, the Lagrangian spheres $\Lambda_{\gamma_i}^\pm$. The complement
\[
    \Sigma\smallsetminus  \gamma_1 \cup \gamma_2 
\]
is the union of two open disks $D_1$ and $D_2$ each containing two marked points, with $\partial D_i= \gamma_i$, together with an annulus $A$ which contains $\text{Fix}(\tau)$ as a core curve which passes through one marked point. Suppose $\Lambda_\tau$ and $\Lambda_{\tau'}$ are Hamiltonian isotopic. Then by Theorem \ref{thm:introcp2blowupfirstresult}, we may assume that $\text{Fix}(\tau')$ is disjoint from $\gamma_1$ and $\gamma_2$. If $\text{Fix}(\tau')$ is in $D_1$, then it must pass through one of the two marked points in $D_1$, and $D_1\smallsetminus \text{Fix}(\tau')$ is the union of an annulus and a disk, where the disk contains at most one marked point. This contradicts the fact that $\text{Fix}(\tau')$ must separate $\Sigma$ into disks, each of which contain two marked points. A similar argument holds for $D_2$, implying that $\text{Fix}(\tau')$ must be in the annulus $A$. It follows that $\text{Fix}(\tau')$ intersects $\mathcal{P}$ in the same point as does $\text{Fix}(\tau)$, and that $\text{Fix}(\tau)$ and $\text{Fix}(\tau')$ are isotopic in $\Sigma_{0,5}$.
\end{proof}

\subsubsection{Identification of the Lagrangians} \label{subsubsec:identificationlag}

We now compute the diffeomorphism types of the Lagrangians $\Lambda_\tau$ for an orientation-reversing involution $\tau:\Sigma_{0,5}\to \Sigma_{0,5}$. There are three cases, depending on the value of
\[
   |\mathcal{P}\cap \text{Fix}(\tau)| \in \{1,3,5\}.
\]
See Figure \ref{fig:b5pwebs} for the corresponding webs. In this section we view $SU(2)$ as the unit quaternions. Recall that the trace of an $SU(2)$ matrix is twice the real part of the corresponding quaternion.

\begin{prop} \label{prop:lagidentification}
Let $\tau$ be an orientation-reversing involution of $\Sigma_{0,5}$ and set $r=|\mathcal{P}\cap \textup{Fix}(\tau)|$. Then the Lagrangian $\Lambda_\tau$ is diffeomorphic to $(r+1)\mathbb{R}\mathbb{P}^2$.\\
\end{prop}

\begin{proof}
We consider the three cases $r\in\{1,3,5\}$ separately.\\

\noindent \textbf{Case: } $|\mathcal{P}\cap \text{Fix}(\tau)| =1$. We claim that $\Lambda_\tau\cong 2 \mathbb{R}\mathbb{P}^2$.\\

By the description from \S \ref{subsec:genuszero}, the web character variety $\mathfrak{X}(Y_\tau,K_\tau)$ consists of the conjugacy classes of tuples $(A_1,B_1,B_2,C_1,C_2,H)\in SU(2)^6$ where each entry has real part zero and  
\[
    C_j = H^{-1} B_j H, \qquad \text{Re}(A_1H)=0, \qquad A_1B_1B_2 = C_1C_2.
\]
The first relation eliminates $C_1$ and $C_2$. We conjugate so that $H=\mathbf{i}$ and $A_1= \cos \theta \mathbf{i} + \sin \theta \mathbf{j}$ for some $\theta\in [0,\pi]$. Then $\text{Re}(A_1H)=0$ yields $A_1=\mathbf{j}$. Next, $A_1B_1B_2 = C_1C_2$ gives
\[
   \mathbf{k} B_1B_2 = B_1B_2 \mathbf{i}.
\]
This relation implies that $B_1B_2$ lies in the circle
\[
    S = \{ a + b\mathbf{i} - a\mathbf{j} + b \mathbf{k} \; \mid \; a^2+ b^2 = \frac{1}{2} \} \subset SU(2) =S^3
\]
Thus $\mathfrak{X}(Y_\tau,K_\tau)$ is the preimage of the circle $S$ under the multiplication map
\[
    m:S^2  \times S^2  \to S^3
\]
where $S^2$ is identified with the elements in $SU(2)$ which have zero real part. Note that in Euclidean terms, $m(v,v')=-v\cdot v' + v\times v'$. The critical values of $m$ are $\pm \text{id}$ and thus $m$ is a smooth fiber bundle over $SU(2)\smallsetminus \{\pm \text{id}\}$, with fibers diffeomorphic to
\[
    m^{-1}( \mathbf{j}  ) = \{ (v,v')\in S^2\times S^2 \; \mid \; v\cdot v' =0, v\times v' = (0,1,0) \} \cong S^1
\]
where the diffeomorphism to $S^1$ maps $(v,v')$ to $v$, which necessarily lies in the circle in $S^2$ which intersects the sphere in the $xz$-plane. Thus $m^{-1}(S)$ is a circle bundle over $S$. As $S$ bounds a disk $D\subset SU(2)\smallsetminus \{\pm \text{id}\}$, and $m^{-1}(D)$ is a circle bundle over $D$, it follows that $m^{-1}(S)$ is a trivial circle bundle, which implies that $\mathfrak{X}(Y_\tau,K_\tau)$ is a $2$-torus.

The covering transformation of the double cover $\mathfrak{X}(Y_\tau,K_\tau)\to \Lambda_\tau$ is the map induced by $H\mapsto -H$ leaving other terms fixed. Having conjugated $H=\mathbf{i}$ and $A_1=\mathbf{j}$, this involution is given by conjugation by $\mathbf{j}$. On the circle $S$, this is the orientation-reversing reflection given by $(a,b)\mapsto (a,-b)$. Conjugation by $\mathbf{j}$ preserves the fibers $m^{-1}(q_\pm)$ where $q_\pm = \pm (1-\mathbf{j})/\sqrt{2}$. Each such fiber is given by unit vectors perpendicular to $\mathbf{j}$, and conjugation acts by the map $v\mapsto -v$, which is orientation-preserving on the fiber. In particular, the covering transformation on $\mathfrak{X}(Y_\tau,K_\tau)$ is orientation-reversing. The quotient of a $2$-torus by an orientation-reversing free involution is diffeomorphic to $2\mathbb{R}\mathbb{P}^2$.\\

\noindent \textbf{Case: } $|\mathcal{P}\cap \text{Fix}(\tau)| =3$. We claim that $\Lambda_\tau\cong 4 \mathbb{R}\mathbb{P}^2$.\\

In this case $\mathfrak{X}(Y_\tau,K_\tau)$ consists of the conjugacy classes of tuples $(A_1,A_2,A_3,B_1,C_1,H)$ where $A_3$, $A_3A_2^{-1}$, $A_2A_1^{-1}$, $B_1$, $C_1$ and $H$ have real part zero, and
\[
    C_1 = H^{-1} B_1 H,  \qquad \text{Re}(A_iH)=0,  \qquad A_1 B_1 = C_1.
\]
The first relation eliminates $C_1$. Next, as in the previous case, we conjugate $H=\mathbf{i}$ and $A_3= \cos \theta \mathbf{i} + \sin \theta \mathbf{j}$ for some $\theta\in [0,\pi]$. Then $\text{Re}(A_3H)=0$ yields $A_3=\mathbf{j}$. Next, $A_1 B_1 = C_1$ becomes $A_1= H B_1 H B_1$ which eliminates $A_1$. The relations $\text{Re}(A_3A_2^{-1})=0$ and $\text{Re}(A_2H)=0$ imply $A_2$ has neither an $\mathbf{i}$ nor a $\mathbf{j}$ component. We are left with variables
\[
   A_2 = \cos \phi  + \sin \phi \mathbf{k}, \qquad B_1 = x\mathbf{i} + y \mathbf{j} + z\mathbf{k}
\]
where $x^2+y^2+z^2=1$, and these are subject to $\text{Re}(A_2A_1^{-1})=0$, which is equivalent to the relation $\text{Re}(A_2 B_1 \mathbf{i} B_1 \mathbf{i})=0$, which is in turn equivalent to
\begin{equation}\label{eq:4rp2eq}
    (x^2 - y^2 - z^2) \cos\phi = 2 x y \sin \phi.
\end{equation}
This represents $\mathfrak{X}(Y_\tau,K_\tau)$ as a hypersurface of $S^1\times S^2$, with domain coordinates $(e^{\mathbf{i}\phi},(x,y,z))$. Consider the region $R_\pm\subset \mathfrak{X}(Y_\tau,K_\tau)$ corresponding to solutions with $\pm z \geq 0$. Note that in $R_\pm$ we have $z=\pm \sqrt{1-x^2-y^2}$. Consider the map
\[
    \pi_\pm:R_\pm\to D^2
\]
to the unit disk in $\R^2$ obtained by projecting to $(x,y)$. This map is $2$-to-$1$ whenever at least one of $x^2-y^2-z^2$ or $2xy$ is nonzero, since in these cases equation \eqref{eq:4rp2eq} has two solutions $\phi$ (related by adding $\pi$) for fixed $x,y$. If $x^2-y^2-z^2=2x^2-1$ and $2xy$ are zero, then 
\[
    (x,y)=(\pm 1/\sqrt{2},0).
\]
Over these two points the angle $\phi$ is arbitrary, so the fibers $\pi_\pm^{-1}(\pm 1/\sqrt{2},0)$ are circles. In particular, $\pi_\pm$ is a double cover over $D^2\smallsetminus \{(\pm 1/\sqrt{2},0)\}$. This double cover is trivial. To see this, note that this twice punctured disk deformation retracts onto the theta graph $\partial D^2\cup  \{x=0 \}\cap D^2$. Over $\partial D^2$, where $z=0$, write $x=\cos \psi$ and $y=\sin \psi$, and \eqref{eq:4rp2eq} becomes
\[
     \cos 2 \psi \cos \phi  = \sin 2\psi \sin \phi.
\]
A trivialization of $\pi_\pm$ over $\partial D^2$ is induced by the section $\phi\equiv \pi/2-2\psi\pmod{2\pi}$. Over the vertical arc $\{x=0 \}\cap D^2$, equation \eqref{eq:4rp2eq} stipulates that $\cos \phi=0$, and the section over the boundary extends to $\{x=0\}$ by setting $\phi\equiv -\pi/2\pmod{2\pi}$.

From this, $R_\pm$ is homeomorphic to the result of taking two copies of $D^2$ identified at the points $(\pm 1/\sqrt{2},0)$, and replacing the two glued up points with circles. It follows that $R_\pm$ is homeomorphic to a genus $1$ surface with two disjoint open disks removed. For a fixed orientation of $R_\pm$, $\pi_{\pm}$ identifies one component of $\partial R_\pm$ with $\partial D^2$ in an orientation-preserving way, and the other one in an orientation-reversing way. In particular, $\chi(R_\pm)=-2$. The closed orientable surface $\mathfrak{X}(Y_\tau,K_\tau)$ is the union of $R_+$ and $R_-$ glued along their boundary circles, and thus
\[
    \chi \left( \mathfrak{X}(Y_\tau,K_\tau) \right) = -4.
\]
The involution corresponding to the covering transformation $\iota$ of $\mathfrak{X}(Y_\tau,K_\tau)\to \Lambda_\tau$ is induced by conjugation by $\mathbf{j}$, yielding $\iota(e^{\mathbf{i}\phi},(x,y,z))=(e^{-\mathbf{i}\phi}, (-x,y,-z))$. On the two circles $\partial R_\pm$, from the comments above, $\iota$ interchanges the circles in an orientation-preserving way. Moreover, $\iota$ negates the normal direction to $\partial R_\pm$, as $z\mapsto -z$ interchanges $R_+$ and $R_-$. Thus the involution is orientation-reversing. The quotient $\Lambda_\tau=\mathfrak{X}(Y_\tau,K_\tau) /\iota$ is thus a non-orientable surface with
\[
    \chi\left( \Lambda_\tau \right) = -2
\]
and from this it follows that $\Lambda_\tau$ is diffeomorphic to $4\mathbb{R}\mathbb{P}^2$.\\

\noindent \textbf{Case: } $|\mathcal{P}\cap \text{Fix}(\tau)| =5$. We claim that $\Lambda_\tau\cong 6 \mathbb{R}\mathbb{P}^2$.\\

In this case $\mathfrak{X}(Y_\tau,K_\tau)$ consists of the conjugacy classes of tuples $(A_1,A_2,A_3,A_4, A_5,H)$ of elements in the unit quaternions $SU(2)$ where $A_2, A_5,H$ have real part zero, and
\[
    \text{Re}(A_iH)=\text{Re}(A_5A_4^{-1})=\text{Re}(A_4A_3^{-1})=\text{Re}(A_3A_2^{-1})=0,  \qquad A_1 =1.
\]
We may conjugate so that $H=\mathbf{k}$ and $A_2=\mathbf{i}$. Then using $\text{Re}(A_iH)=\text{Re}(A_3 A_2^{-1})=\text{Re}(A_5)=0$, we may write $A_3=\cos{\phi}+\sin{\phi}\mathbf{j}  $, $A_5= \cos{\psi}\mathbf{i}+\sin{\psi}\mathbf{j}  $, and $A_4=x+y\mathbf{i}+z\mathbf{j}$. We have
\[
    \mathfrak{X}(Y_\tau,K_\tau)\cong \big\{((\phi, \psi), (x,y,z)) \in T^2\times S^2 \, |\, y\cos{\psi} + z\sin{\psi}=0, \; x\cos{\phi} + z\sin{\phi}=0  \big\}
\]
where the two equations appearing follow from $\text{Re}(A_5A_4^{-1})=0$ and $\text{Re}(A_4A_3^{-1})=0$. Projection to the first factor induces a map $f:\mathfrak{X}(Y_\tau,K_\tau)\to T^2$. The fiber of $f$ over any point of $T^2$ not equal to one of the four points $(\pm \pi/2, \pm \pi/2)$ is given by the pair of points
\[
    \pm \frac{A_3\times A_5}{|A_3\times A_5|}.
\]
where we identify $\mathbb{R}^3=\text{span}(1,\mathbf{i},\mathbf{j})$. We see that $f$ is a double covering over the $4$-punctured torus. The fiber over any one of the four special points $(\pm\pi/2,\pm\pi/2)$ is give by $(x,y,z)\in S^2$ such that $z=0$, which is an equatorial circle. Thus similar to the previous case, we may realize $\mathfrak{X}(Y_\tau,K_\tau)$ as the result of taking a double covering of a torus with four open disks removed and gluing in annuli to fill the boundary components. From this we compute 
\[
    \chi \left( \mathfrak{X}(Y_\tau,K_\tau) \right) = -8.
\]
In fact, the character variety $\mathfrak{X}(Y_\tau,K_\tau)$ is identified with the moduli space of linkages $\mathscr{M}_{5}(S^2)$ as explained in \S \ref{subsec:linkages}, and this latter space is shown to be an oriented genus $5$ surface in \cite{galitzer1997moduli}, see also \cite[\S 6]{kapovich1999moduli}. In a similar fashion to the previous case it can be checked that the involution $\iota$ on $\mathfrak{X}(Y_\tau,K_\tau)$ with quotient the Lagrangian $\Lambda_\tau$ is orientation-reversing. Thus
\[
    \chi\left( \Lambda_\tau \right) = -4
\]
and thus $\Lambda_\tau$ is diffeomorphic to $6\mathbb{R}\mathbb{P}^2$.
\end{proof}

For $r>1$, an alternative way to argue that the Lagrangians $\Lambda_\tau$ above are non-orientable is to use their characterization as real loci of antiholomorphic involutions on $M_{0,5}$ as in the proof of Theorem \ref{thm:reallags} below, and appeal to the possible real loci of real del Pezzo surfaces, see \cite[\S 17.1]{dik}. 

\begin{proof}[Proof of Theorem \ref{thm:reallags}]
    The result follows from Corollary \ref{cor:inv05case} once we can show that any real Lagrangian $L=(r+1)\mathbb{R}\mathbb{P}^2\subset \text{Bl}_5\mathbb{C} \mathbb{P}^2 $ as defined in the introduction is symplectomorphic to a Lagrangian of the form $\Lambda_\tau$ where $|\mathcal{P}\cap \text{Fix}(\tau)|=r$.

    First, we claim that there is complex structure $J$ on $M_{0,5}$ for which the symplectic form $\omega$ of $M_{0,5}$ is an anti-canonical K\"{a}hler form, and that $\tau^\ast:M_{0,5}\to M_{0,5}$ is anti-holomorphic with respect to $J$. This follows by adapting observations that go back to Atiyah and Bott \cite{atiyah-bott}. Choose a finite-area hyperbolic metric $g$ on $\Sigma\smallsetminus \mathcal{P}$ for which $\tau$ is an isometry. Then using the notation of \S \ref{sec:antisymplectic}, there is an integrable complex structure $J$ on $M_{0,5}$ which on the tangent space $H^1_A$, with its interpretation as a space of bundle-valued $L^2$-harmonic forms, is induced by the Hodge star $\star_g$. That the symplectic form $\omega$ as defined in \S \ref{sec:antisymplectic} is compatible with this complex structure follows from:
    \[
        \omega(J \alpha, J \beta) = -\frac{1}{4\pi^2}\int_\Sigma \text{tr}( \star_g \alpha \wedge \star_g \beta) = -\frac{1}{4\pi^2}\int_\Sigma \text{tr}(  \alpha \wedge  \beta) = \omega(\alpha,\beta).
    \]
    As $\tau$ is orientation-reversing, it negates $\ast_g$, implying $\tau^\ast:M_{0,5}\to M_{0,5}$ is anti-holomorphic with respect to $J$. This gives the claimed properties of $\tau^\ast$ with respect to $J$. That $\omega$ is anti-canonical follows from \cite{mw} and our choice of normalization. Write $J_1=J$, $\tau_1^\ast=\tau^\ast$, $\omega_1=\omega$.
    
    Next, suppose the real Lagrangian $L\subset M_{0,5}$ is the fixed point set of $\tau^\ast_0$ where $\tau_0^\ast$ is anti-holomorphic with respect to a complex structure $J_0$, and $\omega_0$ is an anticanonical K\"{a}hler form for $J_0$. By Proposition \ref{prop:lagidentification}, $\Lambda_\tau$ is diffeomorphic to $(r+1)\mathbb{R}\mathbb{P}^2$. By \cite[\S 17.3]{dik}, two real structures on $ M_{0,5}$ (which is a degree $4$ del Pezzo surface) with diffeomorphic fixed point sets are deformation equivalent. Thus there is a $1$-parameter family $(J_t,\tau^\ast_t)$ with $t\in [0,1]$ interpolating between the two pairs $(J_0,\tau^\ast_0)$ and $(J_1,\tau^\ast_1)$ above, where each $J_t$ is a complex structure on $M_{0,5}$, each $\tau^\ast_t$ is an involution which is anti-holomorphic with respect to $J_t$. 
    
    By applying a smooth isotopy we may assume that $\tau^\ast_t=\tau^\ast$ is constant in $t$. Choose K\"{a}hler structures $\omega'_t$ interpolating between $\omega_0$ and $\omega_1$ such that $[\omega'_t]=c_1(M_{0,5},J_t)$. This cohomology class is constant. Then setting $\omega_t=(\omega'_t-\tau^\ast \omega'_t)/2$ gives a family of symplectic forms $\omega_t$ interpolating between $\omega_0$ and $\omega_1$ such that $\tau^\ast \omega_t = -\omega_t$. Applying the anti-symplectic variant of the Moser trick, see for example \cite[Prop. 2.30]{rieser}, we obtain diffeomorphisms $\psi_t:M_{0,5}\to M_{0,5}$ such that
    \[
        \psi_t^\ast \omega_0 = \omega_t, \qquad \psi_t \tau^\ast = \tau^\ast\psi_t.
    \]
    Thus $\psi_1$ is a symplectomorphism from $(M_{0,5},\omega_1)$ to  $(M_{0,5},\omega_0)$ such that $\psi_1(\Lambda_\tau)=L$.    
\end{proof}

\section{Lagrangians in the intersection of two quadrics in $\mathbb{C}\mathbb{P}^5$}
\label{sec:quadrics}

Let $Q_1\cap Q_2$ be the intersection of two generic quadrics in $\mathbb{C}\mathbb{P}^5$ equipped with an anti-canonical symplectic structure. As mentioned in the introduction, this symplectic manifold may be identified with $M(\Sigma,v)$ where $\Sigma$ is a genus $2$ surface and $v$ is any odd number of points on $\Sigma$. Recall that since the symplectomorphism type of $M(\Sigma,v)$ is independent of the choice of $v$, we sometimes simply write $M_2^{\text{odd}}$ for this moduli space. 

Let $\mathcal{C}^\text{tw}(\Sigma,v)$ be the sign-twisted curve complex defined in \S \ref{subsec:stdodd}. To a vertex $[\gamma,\epsilon]$ in this complex where $\gamma$ is non-separating on $\Sigma$, there is an associated Lagrangian $\Lambda_\gamma^\epsilon$ defined as follows. Attach a $2$-handle to $\Sigma\times [0,1]$ along $\gamma\times \{1\}$. The result has two boundary components: one is $\Sigma\times \{0\}$ and the other is a $2$-torus. To this torus glue in a solid torus with a core circle $K_\gamma$. Let $w_\gamma^+$ be the result of taking $[0,1]\times v$ and connecting $|v|-1$ of the points on the torus boundary by trivial arcs, in pairs, and connecting the remaining point to $K_\gamma$ by an arc. Let $w_\gamma^-$ be the union of $w_\gamma^+$ with a circle in $Y_\gamma\smallsetminus K_\gamma \cup w_\gamma^+$ that intersects the core of the $2$-handle in a single point transversely. The resulting triple $(Y_\gamma,K_\gamma,w_\gamma^\epsilon)$ is a standard triple with boundary $(\Sigma,v)$ and the Lagrangian is  
\[
    \Lambda_\gamma^\epsilon := \mathfrak{X}(Y_\gamma,K_\gamma,w_\gamma^\epsilon) \subset M(\Sigma,v).
\]
Recall that we write $\mathcal{N}(\Sigma,v)$ for the subcomplex of ${\mathcal{C}}^\text{tw}(\Sigma,v) $ whose simplices are spanned by the non-separating curves. In \cite[Theorem 1.6]{ds-punctured}, it is proved that the assignment
\[
   \mathcal{N}(\Sigma,v)^{(0)}   \longrightarrow  \left\{ \begin{array}{cc} \textup{Lagrangian spheres in } Q_1\cap Q_2 \\ \textup{ up to Hamiltonian isotopy}\end{array}\right\},
\]
sending $[\gamma,\epsilon]$ to $\Lambda_\gamma^\epsilon$, is an injection.  It is also shown in \cite{ds-punctured} that two distinct Hamiltonian isotopy classes of Lagrangians in the image of the above assignment can be displaced if and only if the corresponding curves in $\Sigma$ (forgetting signs) can be displaced by isotopy in $\Sigma$. We aim to extend this narrative to the case of the Lagrangians $\Lambda_\tau$.

The following is an analogue of Theorem \ref{thm:introcp2blowupfirstresult}.

\begin{theorem} \label{thm:genus2conds}
    Let $\tau$ be an orientation-reversing involution of $(\Sigma,v)$ where $\Sigma$ has genus $2$ and $v$ is an odd number of points on $\Sigma$. Let $[\gamma,\epsilon]\in \mathcal{N}(\Sigma,v)^{(0)} $. Then the following are equivalent:
    \begin{enumerate}[label=\textup{(\roman*)}]
        \item \label{list:item1tfae5ptblowupintrog2} $\Lambda_\tau$ and $\Lambda_\gamma^\epsilon$ are displaceable by Hamiltonian isotopy in $Q_1\cap Q_2$.
        \item \label{list:item2tfae5ptblowupintrog2} $\gamma$ and $\tau(\gamma)$ are displaceable by isotopy in $\Sigma$ and $[\gamma,\epsilon]\neq [\tau(\gamma),(-1)^{\gamma\cdot \textup{Fix}(\tau)}\epsilon]$.
    \end{enumerate}
    If $\Sigma/\tau$ is orientable, then these conditions are equivalent to the condition that $\gamma$ is displaceable from $\textup{Fix}(\tau)$ and not isotopic to a component $C\subset \textup{Fix}(\tau)$ for which $|C\cap v|$ is even.
\end{theorem}

\begin{proof}
The argument is similar to that of Theorem \ref{thm:introcp2blowupfirstresult}, and is an application of Proposition \ref{prop:stdpairdispoddchar}. Thus we first consider the relevant disk sets. By \cite[Lemma 10.3]{ds-punctured}, we have
\[
    \underline{\mathscr{N}}(Y_\gamma,K_\gamma) = \{\gamma\}
\]
and that isotopy classes of curves in $\underline{\mathscr{A}}(Y_\gamma,K_\gamma)$ are non-separating curves distinct from and displaceable from $\gamma$. We can say more. Let $\nu(K_\gamma)$ be a regular neighborhood of $K_\gamma$. Then $Y_\gamma\smallsetminus \nu(K_\gamma)$ can be identified with the union of $[0,1]\times \Sigma$ and the attached $2$-handle $D^2\times [-1,1]$ along a collar neighborhood of $\gamma\times\{1\}$. Thus $D^2\times \{0\}$ is attached to $\gamma$ and $D^2\times \{\pm 1\}$ to pushoffs $\gamma_\pm$ of $\gamma$. Note that $\gamma_\pm$ define loops on the torus boundary of $Y_\gamma\smallsetminus \nu(K_\gamma)$, each of which bounds a disk.

Suppose $\gamma'$ is a non-separating essential simple closed curve in $\partial Y_\gamma = \Sigma\times \{0\}$ which is not isotopic to and is disjoint from $\gamma$. We may assume $\gamma'$ is away from the attaching region of the $2$-handle, so $A=\gamma'\times [0,1]$ defines an annulus in $Y_\gamma\smallsetminus \nu(K_\gamma)$. If $\partial A\smallsetminus \gamma'$ is not essential in the torus boundary component of $Y_\gamma\smallsetminus \nu(K_\gamma)$, then it is isotopic to one of the two loops $\gamma_\pm$. However, in this case, $\gamma'$ is isotopic to $\gamma$, contradiction. Thus $\partial A\smallsetminus \gamma'$ is essential on $\partial \nu(K)$. In summary,
\[
    \underline{\mathscr{A}}(Y_\gamma,K_\gamma) =  \{[\gamma'] \; \mid \; [\gamma']\neq [\gamma], \; \gamma\cap \gamma' = \emptyset,   \gamma' \textup{ non-separating}\} \subset  \mathcal{C}(\Sigma )^{(0)}. 
\]
Moreover, by \cite[Lemma 10.3]{ds-punctured} we also have
\[
    \mathscr{N}(Y_\gamma,K_\gamma,w_\gamma^\epsilon) = \{ [\gamma,\epsilon] \} \subset \mathcal{N}(\Sigma,v).
\]

With a view towards applying Proposition \ref{prop:stdpairdispoddchar}, we next consider the condition
\begin{equation} \label{eq:genus2oddpflistintcond}
    \mathscr{D}(Y_\gamma,K_\gamma,w_\gamma^\epsilon) \cap \sigma_\tau(\mathscr{D}(Y_\gamma,K_\gamma,w_\gamma^\epsilon)) \neq \emptyset.
\end{equation}
If the intersection contains a non-separating class, then this class must be $[\gamma,\epsilon]$, which by the above remarks must satisfy $[\gamma,\epsilon]=[\tau(\gamma),(-1)^{1+\gamma\cdot \text{Fix}(\tau)}\epsilon]$. It if contains a separating curve class $\delta$, then $\delta$ divides $\Sigma$ two punctured tori. Arguing as in \cite[Theorem 1.6]{ds-punctured}, we obtain that $\gamma$ and $\tau(\gamma)$ are contained in distinct punctured tori, and thus $\gamma$ and $\tau(\gamma)$ are non-isotopic and displaceable. Furthermore, by the descriptions of the disk sets above,
\begin{equation}\label{eq:proofofm05nonemptyintg2}
        \underline{\mathscr{N}}(Y_\gamma,K_\gamma) \cap \boldsymbol{\tau} (\underline{\mathscr{A}}(Y_\gamma,K_\gamma) ) \neq  \emptyset
    \end{equation}
holds if and only if $\gamma$ and $\tau(\gamma)$ are not isotopic and displaceable by isotopy in $\Sigma $. Proposition \ref{prop:stdpairdispoddchar} implies $\Lambda_\tau$ and $\Lambda_\gamma^\epsilon$ are displaceable by Hamiltonian isotopy if and only if \eqref{eq:genus2oddpflistintcond} or \eqref{eq:proofofm05nonemptyintg2} holds. Given the conditions described above, we obtain that \ref{list:item1tfae5ptblowupintrog2} and \ref{list:item2tfae5ptblowupintrog2} are equivalent. 

Next, suppose $\Sigma/\tau$ is orientable. We will show that the last statement of the theorem is equivalent to \ref{list:item2tfae5ptblowupintrog2}. Fix a $\tau$-invariant hyperbolic metric on $\Sigma$ so that $\gamma_0$ is geodesic in the isotopy class of $\gamma$. Since $\text{Fix}(\tau)$ is separating, the condition $[\gamma,\epsilon]\neq [\tau(\gamma),(-1)^{\gamma\cdot \textup{Fix}(\tau)}\epsilon]$ becomes $[\gamma,\epsilon]\neq [\tau(\gamma), \epsilon]$. Moreover, $\gamma$ and $\tau(\gamma)$ are displaceable if and only if either $\gamma_0\cap \tau(\gamma_0)=\emptyset$ or $\gamma_0 = \tau(\gamma_0)$. First suppose $\gamma_0\cap \tau(\gamma_0)=\emptyset$. In this case $[\gamma,\epsilon]\neq [\tau(\gamma), \epsilon]$ is automatic, as $\gamma$ and $\tau(\gamma)$ are not isotopic. Since $\gamma_0\cap \text{Fix}(\tau)\subset \gamma_0\cap\tau(\gamma_0)$, we obtain that $\text{Fix}(\tau)\cap \gamma_0=\emptyset$, so $\text{Fix}(\tau)$ and $\gamma$ are displaceable. Conversely, since $\Sigma/\tau$ is orientable, $\Sigma\smallsetminus \text{Fix}(\tau)$ is disconnected, so if $\gamma_0$ is disjoint from $\text{Fix}(\tau)$ then $\gamma_0$ and $\tau(\gamma_0)$ lie on different components of $\Sigma\smallsetminus \text{Fix}(\tau)$ and hence are disjoint.

It remains to consider the case when $\gamma$ and $\tau(\gamma)$ are isotopic, or equivalently, $\gamma_0=\tau(\gamma_0)$. Suppose first that $\gamma_0$ is not isotopic to a component of $\textup{Fix}(\tau)$. Then $\tau$ restricted to $\gamma_0$ is a reflection, and upon possibly replacing the choice of $v$ with an equivalent one for which $\gamma_0\cap v=\emptyset$, for the choice of sign $\epsilon_0$ such that $[\gamma,\epsilon] = [\gamma_0,\epsilon_0]$ we obtain
\[
    [\tau(\gamma),\epsilon] = [\tau(\gamma_0),\epsilon_0] =[\gamma_0,\epsilon_0] =  [\gamma, \epsilon],
\]
contradicting $[\gamma,\epsilon]\neq [\tau(\gamma), \epsilon]$. Thus $\gamma_0$ must be isotopic to a component $C\subset \textup{Fix}(\tau)$. By arranging that $\gamma$ is represented by a small pushoff of $C$, a curve representing $\tau(\gamma)$ is the pushoff in the other direction. By performing the obvious isotopy between the pushoffs which passes $v$ through the points $C\cap v$, we see that $[\gamma,\epsilon]\neq [\tau(\gamma), \epsilon]$ in this case is equivalent to $|C\cap v|$ being odd.
\end{proof}

Let $\tau:(\Sigma,v)\to (\Sigma,v)$ be an orientation-reversing involution. Define the parity of circle component $C\subset \text{Fix}(\tau)$ to be the parity of $|v\cap C|$. Although $M(\Sigma,v)$ is only sensitive to the parity of $|v|$, up to symplectomorphism the Lagrangian $\Lambda_\tau$ depends on the underlying involution $\tau:\Sigma\to \Sigma$ and the parities of the components of $\text{Fix}(\tau)$. Up to equivalence, there are five cases, see for example the discussion in \cite{bairdetal}. These are determined by the triple of integers:
\begin{align*}
    (a,b,c)  =\left( 2- |\pi_0\left( \Sigma\smallsetminus \textup{Fix}(\tau) \right)|, \;|\pi_0\left(\textup{Fix}(\tau)\right)|, \;
     \# \textup{ odd components of } \textup{Fix}(\tau)\right)
\end{align*}
Note $a=0$ if and only if $\Sigma/\tau$ is orientable. Call $(a,b,c)$ the {\emph{type}} of $\tau$. Retaining our assumption that $|v|$ is odd, the five possible types are $(0,1,1)$, $(0,3,1)$, $(0,3,3)$, $(1,1,1)$, $(1,2,1)$.

For $\tau$ of a specified type, Theorem \ref{thm:genus2conds} can be used to give a more explicit description of the Lagrangian spheres $\Lambda_\gamma^\epsilon$ that are Hamiltonian displaceable from $\Lambda_\tau$. We illustrate this in the case when $\tau$ is such that $\Sigma/\tau$ is orientable, leaving the other cases to the interested reader.

\begin{corollary}\label{cor:genus2countingdisp}
    Let $\tau$ be an orientation-reversing involution of a genus $2$ surface $(\Sigma,v)$ as above. Suppose that $\Sigma/\tau$ is orientable. Then accounting for the three possible types for $\tau$, we have:
    \begin{enumerate}[label=\textup{(\roman*)}]
        \item If $\tau$ has type $(0,1,1)$, then $\Lambda_\tau$ can be Hamiltonian displaced from infinitely many Hamiltonian isotopy classes of Lagrangian spheres $\Lambda_{\gamma}^\epsilon$.
        \item If $\tau$ has type $(0,3,1)$, then $\Lambda_\tau$ can be Hamiltonian displaced from exactly $2$ Hamiltonian isotopy classes of Lagrangian spheres $\Lambda_{\gamma}^\epsilon$.
        \item If $\tau$ has type $(0,3,3)$, then $\Lambda_\tau$ can be Hamiltonian displaced from exactly $6$ Hamiltonian isotopy classes of Lagrangian spheres $\Lambda_{\gamma}^\epsilon$.
    \end{enumerate}
\end{corollary}

\begin{proof}
Suppose $\Lambda_\tau$ is Hamiltonian displaceable from some $\Lambda_\gamma^\epsilon$. By assumption, $\Sigma\smallsetminus \textup{Fix}(\tau)$ is disconnected. By Theorem \ref{thm:genus2conds}, $\gamma$ may be represented by a curve in the interior of one of the connected components of $\Sigma\smallsetminus \textup{Fix}(\tau)$ such that $\gamma$ is not isotopic to an even component of $\textup{Fix}(\tau)$. 

If $\tau$ has type $(0,1,1)$, then the components of $\Sigma\smallsetminus \textup{Fix}(\tau)$ are each a torus with a disk removed. Any of the infinitely many non-peripheral essential simple closed curves $\gamma$ in either of these components, with a choice of sign $\epsilon$, provides a Lagrangian $\Lambda_\gamma^\epsilon$ displaceable from $\Lambda_\tau$.

If $\tau$ has type $(0,3,1)$ or $(0,3,3)$, then the components of $\Sigma\smallsetminus \textup{Fix}(\tau)$ are pairs of pants. In the case $(0,3,1)$, there is one possibility for $\gamma$, given by the curve isotopic to the odd boundary component of the pair of pants. Together with the sign choice $\epsilon$ (which is related to the choice of component of $\Sigma\smallsetminus \text{Fix}(\tau)$ in which $\gamma$ lies), this gives $2$ possibilities for $\Lambda_\gamma^\epsilon$. In the case $(0,3,3)$, there are three possibilities for $\gamma$, given by the curves isotopic to any of the odd boundary components of the pair of pants; with the sign choice $\epsilon$, this gives $6$ possibilities for $\Lambda_\gamma^\epsilon$. 
\end{proof}

From \cite[Theorem 6.2]{bairdetal}, if $\Sigma/\tau$ is orientable, the diffeomorphism type of $\Lambda_\tau$ is:
\[
    \Lambda_\tau \cong 
    \begin{cases}
   L(4,1)\quad & \tau \text{ is type } (0,1,1) \\[2mm]
    \#_3 S^1\times S^2 \quad & \tau \text{ is type } (0,3,1) \\[2mm]
     T^3 \quad & \tau \text{ is type } (0,3,3)
    \end{cases}
\]

\begin{proof}[Proof of Theorem \ref{thm:manylens}]
    The proof is similar to that of Theorem \ref{thm:many2rps}. Suppose $\Lambda_{\tau_1}$ and $\Lambda_{\tau_2}$ are Hamiltonian isotopic. By assumption, the involutions $\tau_1$ and $\tau_2$ are of type $(0,1,1)$. Note $\textup{Fix}(\tau_1)$ divides $\Sigma$ into two components $F$ and $\tau_1(F)$, each a genus $1$ surface with a single boundary component, $\textup{Fix}(\tau_1)$. By Theorem \ref{thm:genus2conds}, $\Lambda_{\tau_1}$ is Hamiltonian displaceable from the Lagrangian spheres $\Lambda_{\gamma}^\epsilon$ where $\gamma$ is any essential non-separating simple closed curve in $F$ or in $\tau_1(F)$. By another application of Theorem \ref{thm:genus2conds}, since $\Lambda_{\tau_1}$ and $\Lambda_{\tau_2}$ are Hamiltonian isotopic, we obtain that $\text{Fix}(\tau_2)$ is displaceable from all such curves $\gamma$. It follows that $\text{Fix}(\tau_2)$ can be isotoped so that it intersects each of $F$ and $\tau_1(F)$ in collar neighborhoods of their boundaries. The two collars form an annulus with core $\text{Fix}(\tau_1)$, and thus $\text{Fix}(\tau_2)$ is isotopic to $\text{Fix}(\tau_1)$.
\end{proof}

Corollary \ref{cor:genus2countingdisp} can similarly be used to show that there are infinitely many Hamiltonian isotopy classes of embedded Lagrangian $\#_3 S^1\times S^2$ and embedded Lagrangian $T^3$ in $Q_1\cap Q_2$.

\bibliographystyle{acm}
\bibliography{references}

\Addresses 

\end{document}